\documentclass[11pt,a4paper,reqno]{amsart}

\usepackage{amssymb}

\newif\ifPCextras
\PCextrastrue
\ifPCextras
  \IfFileExists{lmodern.sty}{\usepackage[T1]{fontenc}\usepackage{lmodern}}{}
  \IfFileExists{microtype.sty}{\usepackage[expansion=false]{microtype}}{}
\fi

\ifdefined\pdfpagewidth
  \pdfpagewidth=\paperwidth
  \pdfpageheight=\paperheight
\fi

\ifPCextras
  \IfFileExists{hyperref.sty}{%
    \IfFileExists{color.sty}{%
      \usepackage{color}
      \definecolor{linkblue}{rgb}{0.08627,0.26275,0.38824}
      \usepackage[colorlinks,linkcolor=linkblue,citecolor=linkblue,urlcolor=linkblue,
        pdftitle={Long-time existence of the pseudo-Calabi flow},
        pdfsubject={Geometric analysis and Kahler geometry},bookmarksnumbered,bookmarksdepth=3]{hyperref}
      \IfFileExists{bookmark.sty}{\usepackage{bookmark}}{}
    }{}%
  }{}
\fi
\providecommand{\href}[2]{#2}
\providecommand{\pdfbookmark}[3][]{}

\newtheorem{theorem}{Theorem}[section]
\newtheorem{proposition}[theorem]{Proposition}
\newtheorem{lemma}[theorem]{Lemma}
\newtheorem{corollary}[theorem]{Corollary}
\newtheorem{defn}[theorem]{Definition}
\theoremstyle{remark}
\newtheorem{rem}{Remark}[section]
\theoremstyle{plain}
\numberwithin{equation}{section}
\DeclareMathOperator{\tr}{tr}
\DeclareMathOperator{\Ric}{Ric}
\DeclareMathOperator{\osc}{osc}
\DeclareMathOperator{\diam}{diam}
\DeclareMathOperator{\supp}{supp}
\newcommand{\pcArx}[1]{\mbox{\href{https://arxiv.org/abs/#1}{arXiv:#1}}}
\newcommand{\AM}{\operatorname{AM}}
\newcommand{\ep}{\varepsilon}
\newcommand{\Aut}{\operatorname{Aut}}
\newcommand{\ddc}{dd^c}
\allowdisplaybreaks[1]
\title[Long-time existence of the pseudo-Calabi flow]{Long-time existence of the pseudo-Calabi flow}
\author{Xiuxiong Chen, JingRui Cheng and Yulun Xu}
\begin{document}

\begin{abstract}
We prove the conjecture posed by the first named author in 2007,
that the pseudo-Calabi flow exists for all time starting from any
smooth K\"ahler metric on a compact K\"ahler manifold. The main
analytic result is a H\"older estimate in a fixed background metric
for a class of linearized complex Monge-Amp\'ere equations, together
with a weighted Dirichlet integral estimate. We obtain both estimates
before establishing uniform ellipticity. As an application, we give
a flow proof of the theorem of Chen and Cheng that either Donaldson's geodesic stability or the properness of the
$K$-energy modulo automorphisms  implies the existence of a constant
scalar curvature K\"ahler (cscK) metric. Whenever the class contains a cscK metric, the flow converges
smoothly and exponentially to a cscK metric from every smooth
initial metric in the class.
\end{abstract}
\maketitle
\ifPCextras\else\enlargethispage{2pt}\fi

\section{Introduction}\label{sec:1}
The constant scalar curvature K\"ahler metrics (cscK) is a central topic in K\"ahler geometry. In his seminal
work \cite{Calabi,CalabiII}, E.~Calabi proposed to find a canonical
metric in a given K\"ahler class by minimizing the $L^2$ norm of the
scalar curvature and introduced the following Calabi flow:
\begin{equation}
\frac{\partial \varphi}{\partial t}=S_{\varphi}-\bar{S}.
\end{equation}
Here $\varphi$ is the K\"ahler potential and $S_{\varphi}$ denotes the scalar curvature of the metric $\omega_{\varphi}:=\omega+dd^c\varphi$, and $\bar{S}$ is the average scalar curvature. 

The first named author conjectured that the Calabi flow should exist
for all time starting from any K\"ahler metric (see \cite{CHsurf}).
In joint work with Weiyong He \cite{CH}, he proved exponential
convergence of the flow starting sufficiently close to a constant
scalar curvature K\"ahler (cscK) metric. Even though the Calabi flow has very nice geometric properties, the fourth-order nature of the Calabi flow makes it difficult to analyze. This led the first author to apply the inverse of $-\Delta_g$ to $S_g-\bar S$.  This motivates the first named author to consider whether it is possible to consider the ``square root'' of the Calabi flow \cite[p.~2]{CZ}, so that it is more tractable analytically.

The idea was to
apply $(-\Delta_\varphi)^{-1}$ to the function
$S_\varphi-\bar S$ of mean zero and deform the K\"ahler potential
in this direction. This is what is called \emph{pseudo-Calabi flow}.
In this way one obtains a second order parabolic equation. The
price one pays is that the right hand side is now nonlocal. 

More specifically, let $(X,\omega)$ be a compact connected K\"ahler manifold of complex
dimension $n$. Write $g=\omega_\varphi=\omega+\ddc\varphi$, where
$\ddc=i\partial\bar\partial$. Taking $\omega$ as initial metric,
we consider:
\begin{equation}\label{eq:flow}
       \frac{\partial \varphi}{\partial t}=\Delta_g^{-1}(\bar S-S_g),\qquad
       \omega+\ddc\varphi>0,\qquad \varphi(0)=0.
\end{equation}
Here $\Delta_g u=g^{i\bar j}u_{i\bar j}$, $S_g=\tr_g\Ric_g$,
$\Ric_g=-\ddc\log\det(g_{i\bar j})$ and $\bar S$ is the average
of $S_g$. We identify a K\"ahler form with its Hermitian metric.

One may re-write (\ref{eq:flow}) in the following way, upon choosing an additive normalization for $\Delta_g^{-1}$
\begin{equation}\label{eq:pressure}
 \frac{\partial \varphi}{\partial t}=F-P,\qquad
 F=\log\frac{g^n}{\omega^n},\qquad\Delta_g P=\tr_g\theta-\bar S,\qquad \int_X P\,\omega^n=0.
\end{equation}
Here $\theta=\Ric_{\omega}$.
Note that if $[\Ric_\omega]=\lambda[\omega]$, we may write
$\Ric_\omega=\lambda\omega+\ddc h$. Then $P=h-\lambda\varphi$
up to a constant and \eqref{eq:pressure} is exactly the
K\"ahler--Ricci flow $\partial_t g=-\Ric_g+\lambda g$. In general
we have to solve the second equation in \eqref{eq:pressure} for
$P$ for each time slice. We call $P$ the pressure.

The first author suggested that Kai Zheng, then his doctoral student, study this flow, in the hope that a second-order flow might be better
suited to the existence problem for cscK metrics. 
The first named author and Zheng \cite{CZ} proved short-time existence
and stability. In the same paper \cite{CZ}, the first named author proposed the following conjecture \cite[Conjecture 9.3]{CZ}:

\pdfbookmark[2]{Long-time existence conjecture (X. X. Chen, 2007)}{intro-conjecture}
\smallskip
\noindent\textbf{Long-time existence conjecture (X.~X.~Chen, 2007).}
\emph{On a compact K\"ahler manifold, the pseudo-Calabi flow starting
from an arbitrary smooth K\"ahler metric exists for all time.}

The main purpose of the present paper is to prove the above conjecture, and we establish:
\pdfbookmark[2]{Theorem 1.1. Long time existence in every Kahler class}{intro-1.1}
\begin{theorem}[Long-time existence]\label{thm:flow}
For every smooth K\"ahler metric $\omega$ on $X$, the solution of
\eqref{eq:flow} exists smoothly for all $t\ge0$. The evolving metric
is unique.
\end{theorem}
For the existence of cscK, we have that:
\pdfbookmark[2]{Theorem 1.2. Properness and convergence}{intro-1.2}
\begin{theorem}\label{thm:proper}
Suppose that either it is geodesic stable in the sense of Donaldson \cite[Definition 1.4]{CCh} or the $K$-energy is proper modulo the action of automorphism group, then $[\omega]$
contains a cscK metric. Moreover, the pseudo-Calabi flow starting from any
smooth K\"ahler metric in $[\omega]$ converges smoothly and
exponentially to a cscK metric.
\end{theorem}

In 2007 the first named author also asked whether the existence of a
cscK metric implies the convergence of the pseudo-Calabi flow \cite[Question 9.5]{CZ}.
We can now answer this question in the affirmative.

\pdfbookmark[2]{Corollary 1.3. Convergence in a fixed class}{intro-cor-convergence}
\begin{corollary}\label{thm:1.4}
If $[\omega]$ contains a cscK metric, then the pseudo-Calabi flow
starting from any smooth K\"ahler metric in the class converges
smoothly and exponentially to a cscK metric.
\end{corollary}
\begin{proof}
By Berman, Darvas and Lu \cite[Theorem 1.5]{pcReg}, the $K$-energy
is proper modulo $G$ in terms of Aubin's $J$-functional. By Darvas
and Rubinstein \cite[Lemma 5.11]{DR} this is equivalent to
properness in terms of $d_{1,G}$. The result follows from
Theorem~\ref{thm:proper}.
\end{proof}

It would be an interesting question to compare the Calabi flow with the pseudo-Calabi flow. Both equations
are negative gradient flows of the Mabuchi $K$-energy whose critical points are cscK metrics considered in the space of K\"ahler metrics in a fixed class, but with different inner products.  Replacing
the $L^2$ metric on potentials by the Dirichlet inner product
modulo constants gives \eqref{eq:flow} by integration by parts, as discussed in
\cite[Remark 4.1]{CZ}.

Regarding the long time existence results, OpenAI \cite{OAI} reported a finite time singularity in the
Fubini--Study class on $\mathbb{CP}^{10}$ for the Calabi flow. Kitamura \cite{KK}
subsequently gave examples on $\mathbb{CP}^{7}$ with arbitrarily
small initial Calabi energy. Since the scalar curvature of a product is the sum of the scalar
curvatures, taking products with flat complex tori gives examples
in every complex dimension $n\ge7$.

There are more positive news regarding the long time existence of pseudo-Calabi flow. Cheng-Tian \cite{CT} derived a priori estimates on the pseudo-Calabi flow which reduced the long time existence question to a continuity estimate of the pressure term $P$, given by $\Delta_g^{-1}(\tr_gRic_{\omega}-\bar{S})$. Tian-Zheng \cite{TZ} were able to obtain this continuity estimate in the setting of toric K\"ahler manifolds, with a toric-invariant initial data, and obtained long time existence under this setting.

What makes it possible for us to get the long time existence result is the following estimate on the linearized complex Monge-Amp\'ere equations, with only a positive lower and upper bound on the right hand side of complex Monge-Amp\'ere. This estimate is the key analytic input of this work, and we believe it is of independent interest. More specifically, we have:

\begin{theorem}[Elliptic estimates in a fixed K\"ahler class]\label{thm:elliptic}
\leavevmode\pdfbookmark[2]{Theorem 1.4. Elliptic estimates in a fixed Kahler class}{intro-thm-elliptic}%
Let $g=\omega+\ddc\varphi$ be a smooth K\"ahler metric satisfying
\begin{equation}\label{eq:static}
 \|\varphi\|_{L^\infty(X)}
 +\left\|\log\frac{g^n}{\omega^n}\right\|_{L^\infty(X)}\le A.
\end{equation}
 Let $\beta$ be a smooth closed real $(1,1)$-form.
If a smooth real function $Q$ satisfies
\[
 \Delta_gQ=\tr_g\beta,\qquad \|Q\|_{L^\infty(X)}\le A,
\]
then there are $\alpha\in(0,1)$ and $C>0$ such that
\begin{equation}\label{eq:holder}
 \|Q\|_{C^\alpha(X,\omega)}\le C.
\end{equation}
Here $\alpha$ depends only on $(X,\omega)$ and $A$, and $C$ may also
depend on $\beta$.
\end{theorem}

Note that the operator $\Delta_g$ is not uniformly elliptic, so that none of the standard results in elliptic PDE applies. The key structure is that $\Delta_g$ is the linearized operator for the complex Monge-Amp\'ere operator. To be more specific, we note that locally we may write $g=dd^cv$ and $\beta=dd^cb$. If we put $q=Q-b$, then one has:
\[
 \left.\frac{d}{ds}\right|_{s=0}
       \log\det\big((v+s q)_{i\bar j}\big)=\Delta_g q=0 .
\]

For the linearized real Monge-Amp\'ere equation, Caffarelli and
Guti\'errez \cite{CG} proved a Harnack inequality on sections of
a convex function and derived interior Hölder estimates for solutions under their hypotheses on the Monge-Amp\'ere measure. In the complex case, the third named author
\cite{Xu} proved an interior H\"older estimate in a perturbative
setting. Wang and Zhou \cite{WZ} proved a Harnack inequality under
an additional integrability assumption on the coefficients. In the non-perturbative setting without any integrability bounds on the coefficients, we need to make essential use of the fact that the metrics are
globally defined in a fixed K\"ahler class.

\iffalse
Let us compare \eqref{eq:pressure} with the cscK equation
as written by Chen and Cheng~\cite{CChI},
\[
     \omega_\varphi^n=e^F\omega^n,\qquad
     \Delta_g F=\tr_g\theta-\bar S .
\]
In both cases we have exactly the same Poisson equation. In the
cscK case the solution of this equation is, up to a constant, the
logarithm of the volume ratio. Along the pseudo-Calabi flow the
difference $F-P$ is precisely $\frac{\partial \varphi}{\partial t}$.\fi

One may ask how the solution of the complex Monge-Amp\'ere
equation varies with the right hand side. As a consequence of the
proof of Proposition \ref{prop:extension}(1), on densities bounded above and away from zero the
normalized solution depends Lipschitz continuously on the density
from $L^p$ to $C^\alpha$ for $p>n$ and some $\alpha>0$.
See Proposition~\ref{prop:extension}(2).

Now we briefly explain the strategy of proof of Theorem~\ref{thm:elliptic}.
For $0<s\le1$, we introduce
\[
 \omega_s=g/s+\ddc\psi_s>0,\qquad s^n\omega_s^n=e^{\psi_s}\omega^n .
\]
Why do we introduce another metric when we are interested in a
harmonic function of $g$? Observe that
$\Ric_{\omega_s}=\theta+g/s-\omega_s$. By the Chern--Lu inequality we have
a uniform lower bound for $\Ric_{\omega_s}$. More importantly, the positive
term $g/s$ enables us to prove a Nash inequality for $g/s$ on balls
of $\omega_s$. There is still a difficulty with the cutoff functions,
since a gradient bound with respect to $\omega_s$ gives us no such bound
with respect to $g/s$. This is the reason for the approximation
of the distance function in the proof of Proposition~\ref{prop:supersolution}.

Now we explain the organization of this paper. In Section 2, we derive the preliminary $L^{\infty}$ estimates for the quantities $\varphi,\,F,\,P$ as appearing in (\ref{eq:pressure}). In Sections 3 and 4, we explain how to use Theorem \ref{thm:elliptic} to obtain Theorems \ref{thm:flow} and \ref{thm:proper}. We also show that the pseudo-Calabi flow can be used to give a new proof of the regularity of weak minimizers of $K$-energy due to Chen-Cheng(Corollary~\ref{cor:weakmin}). Sections 5--7 give a self-contained proof of Theorem~\ref{thm:elliptic}. Section 8 gives two extensions.

\smallskip

\noindent\emph{AI Disclosure.} The authors used ChatGPT as an assisting tool in the development of the paper. The authors take full responsibility for the contents of the paper.

\section{$L^{\infty}$ Bounds on finite time intervals}\label{sec:zeroth}

Write $V=\int_X\omega^n$ and $\omega_u=\omega+\ddc u$.

All constants in this section depend only on the initial metric unless
a time horizon is indicated.

\begin{lemma}\label{lem:osc}
If $\omega_u>0$ and $\omega_u^n\le e^D\omega^n$, then
$\osc_X u\le C(1+D)$.
\end{lemma}

\begin{proof}
Normalize $\sup_Xu=0$. Uniform exponential integrability gives a
$\delta>0$ such that $V^{-1}\int_Xe^{-2\delta u}\omega^n\le C$.
Set $Z=V^{-1}\int_Xe^{-\delta u}\omega^n$ and solve
\[
 \omega_b^n=Z^{-1}e^{-\delta u}\omega^n,\qquad \sup_Xb=0
\]
by Yau's theorem \cite{Yau}. Since $1\le Z\le C^{1/2}$, the density is
bounded in $L^2$ and Ko\l odziej's estimate \cite{Kol} gives
$\|b\|_\infty\le C$. For both estimates see also
\cite[Theorems 1.8 and 1.9]{GT} in the fixed-class case.

At a minimum $x_0$ of $u-b$ we have $\omega_u(x_0)\ge\omega_b(x_0)$, whence
$e^D\ge Z^{-1}e^{-\delta u(x_0)}$. The assertion follows from
$\inf_Xu\ge u(x_0)-\osc_X b$.
\end{proof}

\begin{lemma}\label{lem:pressure}
At each time at which the solution of \eqref{eq:pressure} is smooth,
\[
 \|P\|_\infty\le C(1+\sup_X F).
\]
\end{lemma}

\begin{proof}
Let $m$ be a median of $P$ with respect to $d\nu=g^n/V$.
For $\sigma\in\{-1,1\}$ put $q=\sigma(P-m)$. Take a smooth function
$0\le\chi\le1$ vanishing on $(-\infty,1/2]$ and equal to one on
$[1,\infty)$. For either sign, the definition of a median gives
\[
 \int_X\chi(q)\,d\nu\le\nu\{q>1/2\}\le\nu\{q>0\}\le\tfrac12 .
\]
Thus the equation
\[
 \omega_a^n=\left(1+\chi(q)-\int_X\chi(q)\,d\nu\right)g^n
\]
has a positive right-hand side of total mass $V$. By
Lemma~\ref{lem:osc}, its solution satisfies
\[
 \osc_Xa+\osc_X\varphi\le C(1+\sup_X F).
\]
On $\{q\ge1\}$ the arithmetic--geometric mean inequality gives
\[
 \Delta_g(a-\varphi)=\tr_g\omega_a-n
 \ge n\big((3/2)^{1/n}-1\big)=:c>0.
\]
Choose $A_0\omega\ge\pm\theta$ and $B_0c>nA_0+|\bar S|$. On this set,
\[
 \Delta_g\big(q-A_0\varphi+B_0(a-\varphi)\big)
 \ge\tr_g(A_0\omega+\sigma\theta)-nA_0-\sigma\bar S+B_0c>0.
\]
The maximum is therefore attained where $q<1$. Thus
$\sup_Xq\le1+A_0\osc_X\varphi+B_0\osc_X(a-\varphi)$.
Both signs together bound $\osc_XP$, and the normalization in
\eqref{eq:pressure} gives the claim.
\end{proof}

\begin{proposition}\label{prop:zeroth}
If \eqref{eq:pressure} has a smooth solution on $[0,T)$, $T<\infty$,
then
\begin{equation}\label{eq:zeroth}
 \sup_{t<T}\big(\|F\|_\infty+\|P\|_\infty+
 \|\varphi\|_\infty+\|\frac{\partial \varphi}{\partial t}\|_\infty\big)\le C_T.
\end{equation}
\end{proposition}

\begin{proof}
Differentiating the volume form and using \eqref{eq:pressure}, we find
\[
 (\partial_t-\Delta_g)F=\bar S-\tr_g\theta,\qquad
 (\partial_t-\Delta_g)\varphi=F-P-n+\tr_g\omega .
\]
Choose $A_0$ as in Lemma~\ref{lem:pressure} and set $N(t)=\|F(t)\|_\infty$.
The lemma implies
\[
 (\partial_t-\Delta_g)(\pm F-A_0\varphi)\le C(1+N(t)),\qquad
 |\frac{\partial \varphi}{\partial t}|\le C(1+N(t)).
\]
Both $F$ and $\varphi$ vanish initially. Applying the maximum principle
on $[0,t]$, $t<T$, and integrating the second inequality gives
$N(t)\le C\int_0^t(1+N(r))\,dr$. Gr\"onwall's inequality and
\eqref{eq:pressure} prove \eqref{eq:zeroth}.
\end{proof}

\section{Proof of Theorem~\ref{thm:flow}    (assuming Theorem~\ref{thm:elliptic})}
First we show that the pressure term $P$ is equi-continuous on $X$, uniformly for $t\in [0,T]$ for any $T<\infty$. More precisely, we have:
\begin{proposition}\label{prop:equi}
Let $g=\omega+\ddc\varphi$ be a smooth K\"ahler metric
and let $P$ be a smooth real-valued function satisfying
\[
\Delta_g P=\tr_g\theta-\bar S.
\]
Suppose that for some $A>0$,
\[
\|\varphi\|_{L^\infty(X)}\le A,\qquad
\|P\|_{L^\infty(X)}\le A,\qquad
\left\|\log\frac{g^n}{\omega^n}\right\|_{L^\infty(X)}
\le A.
\]
Then there exist $\alpha\in(0,1)$ and $C>0$,
depending only on $A$ and $(X,\omega)$, such that
\[
\|P\|_{C^\alpha(X,\omega)}\le C.
\]
\end{proposition}
\begin{proof}
Note that the equation of $P$ reads:
\begin{equation}
\Delta_gP=\tr_g\theta-\bar{S}.
\end{equation}
On the other hand, $\Delta_g\varphi=n-\tr_g\omega.$ Therefore, we may consider 
\begin{equation}\label{eq:Q}
 Q=P+\frac{\bar S}{n}\varphi,\qquad
 \beta=\theta-\frac{\bar S}{n}\omega .
\end{equation}
Then we would have $\Delta_gQ=\tr_g\beta$. Also we  have $\|Q\|_{L^{\infty}(X)}\le (1+\frac{|\bar{S}|}{n})A$. Therefore, we are in a position to apply Theorem \ref{thm:elliptic} to $Q$ and obtain that:
\begin{equation}\label{7.5new}
\|Q(\cdot)\|_{C^{\alpha'}(X,\omega)}\le C'.
\end{equation}
Here $C'$ has the dependence stated in this proposition. On the other hand, from \cite[Theorem A]{DDGHKZ}, we can conclude that there exists $0<\alpha''<1$ which only depends on $n$, such that:
\begin{equation}\label{7.6new}
\|\varphi\|_{C^{\alpha''(X,\omega)}}\le C''.
\end{equation}
Combining (\ref{7.5new}) and (\ref{7.6new}), the claimed result follows.
\end{proof}

Now we are ready to prove Theorem \ref{thm:flow}.
\begin{proof}[proof of Theorem \ref{thm:flow}]Let $0<T<\infty$ and assume that $\varphi$ solves (\ref{eq:pressure}) on $X\times[0,T)$. It suffices to obtain uniform bounds for all spatial derivatives of $\varphi$ as $t\uparrow T$. First, from Proposition \ref{prop:zeroth}, we know that:
\begin{equation}
\|\varphi\|_{L^{\infty}(X\times[0,T))}+\|\log\frac{g^n}{\omega^n}\|_{L^{\infty}(X\times[0,T))}+\|P\|_{L^{\infty}(X\times[0,T))}\le C_T.
\end{equation}
Therefore, the assumptions of Proposition \ref{prop:equi} are fulfilled and we may conclude that:
\begin{equation}\label{eq:estimateP}
\sup_{t\in [0,T)}\|P(\cdot,t)\|_{C^{\alpha}(X,\omega)}\le C'_T.
\end{equation}
Now we can invoke Corollary 4.7 of \cite{CT} to conclude that all the higher derivatives of $\varphi$ are bounded on $[\frac{T}{2},T)$. Therefore, the pseudo-Calabi flow can be extended beyond $T$. The applicability of Corollary 4.7 in \cite{CT} requires $P(\cdot,t)$ to be sufficiently close (in $L^{\infty}(X)$ sense) to a continuous function on $X$ with some fixed modulus of continuity $\omega(r)$, uniformly for $t\in [0,T)$. The estimate (\ref{eq:estimateP}) is much stronger than what is needed. The uniqueness of smooth solutions has been proved in \cite{CZ}, Theorem 5.1.
\end{proof}

\section{Properness and convergence}\label{sec:proper}
The goal of this section is to prove Theorem \ref{thm:proper}, again assuming Theorem \ref{thm:elliptic} holds. 

First we wish to recall the notion of properness modulo the action of the automorphism group.
Write $G=\Aut_0(X)$ and denote the $K$-energy by $\mathcal M$.
Normalize potentials by setting the Aubin--Mabuchi energy $\AM=0$ as defined by (\ref{AM}) below.
For $\sigma\in G$, let $\sigma\cdot\varphi$ denote the normalized
potential of $\sigma^*g$. Let $d_1$ be the path distance induced by
$\|\xi\|_{1,\varphi}=V^{-1}\int_X|\xi|\,g^n$, where $V=\int_X\omega^n$.
Following \cite[Definition 1.11]{CCh}, we define:
\begin{defn}\label{def:proper}
    We say that $\mathcal M$ is 
proper modulo $G$ if it is bounded from below and satisfies the following condition for every sequence of normalized K\"ahler potentials:
\[
 d_{1,G}(0,\varphi_i):=\inf_{\sigma\in G}d_1(0,\sigma\cdot\varphi_i)
 \longrightarrow\infty
 \quad\Longrightarrow\quad
 \mathcal M(\varphi_i)\longrightarrow\infty .
\]
\end{defn}

In the following, we take the initial metric as the reference metric.
We note that the reference changes $\mathcal M$ by an additive constant and
$d_{1,G}$ from the origin by at most the $d_1$-distance between the
two origins. Indeed, by the first variation of $\AM$ below, the change
of normalized potential is a translation, and pullback preserves the
$d_1$ norm.

\subsection{Energy and choice of automorphisms}\label{sec:energy}
We now normalize the evolving potential by $\AM(\varphi)=0$.
Write $d\nu=g^n/V$ and put
\begin{equation}\label{AM}
 \AM(\varphi)=\frac1{(n+1)V}
 \sum_{\ell=0}^n\int_X\varphi\,g^\ell\wedge\omega^{n-\ell},
 \qquad \mathcal H(\varphi)=\int_X F\,d\nu .
\end{equation}
For a smooth closed real $(1,1)$-form $\chi$, put
\[
 c_\chi=\frac nV\int_X\chi\wedge\omega^{n-1},\qquad
 \mathcal J_\chi(\varphi)=\frac1V\sum_{\ell=0}^{n-1}
 \int_X\varphi\,\chi\wedge g^\ell\wedge\omega^{n-1-\ell}
 -c_\chi\AM(\varphi).
\]
Integration by parts gives
\[
 \frac d{dt}\AM(\varphi)=\int_X\frac{\partial \varphi}{\partial t}\,d\nu,\qquad
 \frac d{dt}\mathcal J_\chi(\varphi)=
 \int_X\frac{\partial \varphi}{\partial t}\,(\tr_g\chi-c_\chi)\,d\nu .
\]
In each sum, differentiating $g^\ell$ and moving $\ddc $ onto $\varphi$
gives $\ell$ times the difference of the current and preceding
integrands with $\varphi$ replaced by $\frac{\partial \varphi}{\partial t}$.
Since $\partial_t d\nu=(\Delta_g\frac{\partial \varphi}{\partial t})d\nu$ and
$\Delta_g F=\tr_g\theta-S_g$, the functional
$\mathcal M=\mathcal H-\mathcal J_\theta$ satisfies
\[
 \frac d{dt}\mathcal M(\varphi)=
 \int_X\frac{\partial \varphi}{\partial t}\,(\bar S-S_g)\,d\nu .
\]
Its differential is invariant under pullback by $G$, so for fixed
$\sigma$ the difference $\mathcal M(\sigma\cdot\varphi)-\mathcal M(\varphi)$
is constant in $\varphi$. If $\mathcal M$ is bounded
below on the class, applying this observation to all integer powers of
$\sigma$ shows that the constant vanishes.

Denote Aubin's functional by $J_{\mathrm A}=V^{-1}\int_X\varphi\,\omega^n-
\AM(\varphi)$ and put
$J_*=\mathcal J_\omega=\AM(\varphi)-\int_X\varphi\,d\nu$.
For $0\le\ell<n$ let
\[
 B_\ell=\frac1V\int_X i\partial\varphi\wedge\bar\partial\varphi
                  \wedge g^\ell\wedge\omega^{n-1-\ell}.
\]
Subtracting consecutive mixed integrals gives
\begin{equation}\label{eq:Js}
 J_{\mathrm A}=\sum_{\ell=0}^{n-1}\frac{n-\ell}{n+1}B_\ell,\qquad
 J_*=\sum_{\ell=0}^{n-1}\frac{\ell+1}{n+1}B_\ell,\qquad
 \int_X|\partial\varphi|_g^2\,d\nu=nB_{n-1}\le(n+1)J_* .
\end{equation}
In particular $J_{\mathrm A}$ and $J_*$ are comparable. Also
\begin{equation}\label{eq:Jtheta}
 |\mathcal J_\theta|\le C(1+J_*) .
\end{equation}
Indeed, these functionals are unchanged by addition of constants.
With $\sup_X\varphi=0$ the Green formula and $\Delta_\omega\varphi\ge-n$
bound $V^{-1}\int_X(-\varphi)\omega^n$. The successive mixed integrals
of $-\varphi$ increase by $B_\ell$, so each is bounded by $C+(n+1)J_*$.
Use $-C\omega\le\theta\le C\omega$ in the formula for $\mathcal J_\theta$.

By the first variation and \eqref{eq:flow}, along every smooth solution
\begin{equation}\label{eq:action}
 -\frac d{dt}\mathcal M(\varphi(t))
 =\int_X|\partial\dot{\varphi}|_g^2\,d\nu=:d(t),\,\,\dot{\varphi}=\partial_t\varphi.
\end{equation}
The function $d(t)$ is unchanged by a fixed pullback. Under the
properness assumption, $\int_0^\infty d(t)\,dt<\infty$ and
$d_{1,G}(0,\varphi(t))$ stays bounded. For each integer $j\ge1$ choose
$\sigma_j\in G$ so that $d_1(0,\sigma_j\cdot\varphi(j))\le C$.
By \cite[Proposition 5.5]{DR} and \eqref{eq:Js},
$J_*(\sigma_j\cdot\varphi(j))\le C$.

Fix $\sigma_j$ on the whole interval $[j,j+1]$ and write
\begin{equation}\label{eq:gj}
 g_j(t)=\sigma_j^*g(t)=\omega+\ddc \varphi_j(t),\qquad
 \AM(\varphi_j(t))=0 .
\end{equation}
Omitting the index $j$, we have $\tr_g\omega-n=-\Delta_g\varphi$ and
\[
 \left|\frac d{dt}J_*\right|
 =\left|\int_X\frac{\partial \varphi}{\partial t}\,\Delta_g\varphi\,d\nu\right|
 \le\sqrt{(n+1)J_*d(t)}
\]
by \eqref{eq:Js}. Integrating the inequality for $\sqrt{1+J_*}$
and applying Cauchy--Schwarz gives
\[
 \sqrt{1+J_*(\varphi_j(t))}
 \le \sqrt{1+J_*(\varphi_j(j))}
 +\frac12\left((n+1)\int_j^{j+1}d(s)\,ds\right)^{1/2},\,\,t\in[j,j+1].
\]
Thus $J_*$ is uniformly bounded throughout each interval $[j,j+1]$.
From the invariance of $\mathcal M$ and
\eqref{eq:Jtheta}, we obtain
\begin{equation}\label{eq:entropy}
 0\le\mathcal H(\varphi_j(t))
 =\mathcal M(\varphi_j(t))+\mathcal J_\theta(\varphi_j(t))\le C ,\,\,\,t\in [j,j+1].
\end{equation}

For the rest of this section we normalize the pressure by the
evolving volume form. Since $\AM(\varphi)=0$, the equation becomes
\begin{equation}\label{eq:normalized}
 \frac{\partial \varphi}{\partial t}=F-P-\mathcal H(\varphi(t)),\qquad
 \Delta_gP=\tr_g\theta-\bar S,\qquad \int_XP\,d\nu=0 .
\end{equation}
Indeed, the two sides of the first equation have the same Laplacian
and both have zero $\nu$-mean.

\subsection{A sublinear oscillation estimate}

\begin{lemma}\label{lem:sublinear}
If $\mathcal H(\varphi)\le C_0$, then with $D=\sup_X F$ and
$q=n/(n+1)$ we have
\[
 \osc_X\varphi+\osc_XP\le C(1+D)^q ,
\]
where $C$ depends only on $C_0$ and $(X,\omega)$.
\end{lemma}

\begin{proof}
Let $u=\varphi-\sup_X\varphi$. As in Lemma~\ref{lem:osc} choose
$\alpha>0$ and $b$ with
\[
 \omega_b^n=Z^{-1}e^{-\alpha u}\omega^n,\qquad
 Z=V^{-1}\int_Xe^{-\alpha u}\omega^n,\qquad Z+\|b\|_\infty\le C .
\]
Set $w(F)=1+\log(1+e^F)$ and $N=\int_Xw(F)\,d\nu$.
Since $F^-e^F\le 1/e$, we have $\int_X F^+\,d\nu\le C_0+1/e$,
so $1\le N\le C$. Solve
\[
 \omega_v^n=N^{-1}w(F)g^n .
\]
The density relative to $\omega^n$ is at most $C(1+D)e^D$.
Thus $\osc_Xv\le C(1+D)$ by Lemma~\ref{lem:osc}.

For $0<\delta\le1/2$, take a minimum point $x$ of
$u-\delta v-(1-\delta)b$. There
$g\ge\delta\omega_v+(1-\delta)\omega_b$. Comparing determinants
with each summand separately gives
\[
 w(F(x))\le N\delta^{-n},\qquad
 e^{F(x)}\ge 2^{-n} Z^{-1}e^{-\alpha u(x)} .
\]
As $F\le w(F)$, these imply $-u(x)\le C\delta^{-n}$. Hence
\[
 \osc_X\varphi\le -u(x)+\delta\osc_Xv+(1-\delta)\osc_Xb
 \le C\big(\delta^{-n}+\delta(1+D)\big).
\]
Take $\delta=\tfrac12(1+D)^{-1/(n+1)}$.

The auxiliary measure $\omega_a^n/V$ in Lemma~\ref{lem:pressure}
is of the form $r\,d\nu$ with $1/2\le r\le2$. Its entropy is at most
$2\int_X F^+\,d\nu+\log 2$ and its log density is at most $D+\log 2$.
Thus the same estimate holds for $\osc_X a$. Applying the maximum
principle in that lemma to both signs of $P-m$ gives the result.
\end{proof}

\subsection{The volume ratio at positive time}

The entropy bound \eqref{eq:entropy} holds in a different coordinate
system on each interval. The following estimate allows us to work on
one interval at a time.

\begin{proposition}\label{prop:uniformzero}
Suppose a smooth solution of \eqref{eq:normalized} on $[0,1]$ satisfies
$\AM(\varphi)=0$ and $\sup_{[0,1]}\mathcal H\le H_0$. Then for any
$0<\eta<1$,
\begin{equation}\label{pc:smoothing}
 \sup_{\eta\le t\le1}\big(\|F(t)\|_\infty+\|\varphi(t)\|_\infty
      +\|P(t)\|_\infty\big)\le C(\omega,H_0,\eta).
\end{equation}
In particular, the constant is independent of the initial volume ratio.
\end{proposition}

\begin{proof}
Put $k=n+1$, $q=n/(n+1)$, $D(t)=\sup_X F(t)\ge0$ and
$b=\max_{X\times[0,1]}t^k F$. Both $\varphi$ and $P$ have zero in
their ranges by the normalizations. Since $kq=k-1$,
Lemma~\ref{lem:sublinear} gives
\[
 t^{k-1}(\|\varphi\|_\infty+\|P\|_\infty)
 \le C t^{k-1}(1+D(t))^q\le C(1+b)^q .
\]
Choose $A>k$ so that $A\omega\ge\omega\pm\theta$. Set
$Y=t^k F-At^{k-1}\varphi$ and $\mathcal L=\partial_t-\Delta_g$.
Since $\mathcal LF=\bar S-\tr_g\theta$, we have
\begin{align*}
 t\mathcal LY={}&-(A-k)t^kF-A(k-1)t^{k-1}\varphi+t^{k+1}\bar S\\
 &+At^k(P+\mathcal H+n)-t^k\tr_g(t\theta+A\omega).
\end{align*}
At a positive maximum of $Y$ we have $t>0$ and $t\mathcal LY\ge0$.
The preceding estimate gives $t^k F\le C(1+b)^q$ there. It follows that
$\sup Y\le C(1+b)^q$, also when the maximum is zero.
Adding back $At^{k-1}\varphi$ gives $b\le C(1+b)^q$.
This bounds $b$ since $q<1$.

Set $t_0=\eta/2$. On $[t_0,1]$ we now have bounds for $\varphi$, $P$
and an upper bound for $F$. For $Z=-(t-t_0)F-A\varphi$,
\[
 \mathcal LZ\le C_\eta-(1+A)F-\tr_g\omega
 \le C_\eta-(1+A)F-ne^{-F/n}\le C'_\eta .
\]
The bound at $t_0$ and the maximum principle bound $Z$ from above.
Dividing by $t-t_0\ge\eta/2$ gives the lower bound for $F$ on $[\eta,1]$.
\end{proof}

From this one can immediately conclude that:
\begin{corollary}\label{cor:higher}
    Suppose a smooth solution of (\ref{eq:normalized}) on [0,1] satisfies AM$(\varphi)=0$ and $\sup_{[0,1]}\mathcal H\le H_0$. Then for any $0<\eta<1$, all the derivatives of $\varphi$, including $\tr_g\omega$ and $\tr_{\omega}g$ can be bounded in terms of $(X,\omega)$, $H_0$ and $\eta$.
\end{corollary}

\begin{proof}
    From Proposition \ref{prop:uniformzero}, we see that on $[\frac{\eta}{2},1]$, $\|F(t)\|_{L^{\infty}}$, $\|\varphi(t)\|_{L^{\infty}}$, $\|P(t)\|_{L^{\infty}}$ are bounded in terms of $(X,\omega)$, $H_0$ and $\eta$. Then we may use Proposition \ref{prop:equi} at each $t \in [\eta/2,1]$ to conclude that 
    \begin{equation}\label{eq:Regq}
        \sup_{t\in [\frac{\eta}{2},1]}\|P(\cdot,t)\|_{C^{\alpha}(X,\omega)}\le C(\omega,H_0,\eta).
    \end{equation}
    
    Using the results of Cheng-Tian \cite{CT}, we can bound all the derivatives of $\varphi$ with the said dependence. 

    To see why this is the case, from (\ref{eq:Regq}) as well as Proposition \ref{prop:uniformzero} (with $\eta$ replaced by $\frac{\eta}{2}$ in that proposition), we may use Theorem 4.3 and Lemma 4.11 in \cite{CT} to conclude that 
    \begin{equation}\label{4.10}
    \begin{split}
&\sup_{t\in [\eta,1]}\|\nabla_{\varphi}F(\cdot,t)\|_{L^p(\omega^n)}\le C_1,\\
&\sup_{t\in [\eta,1]}\|n+\Delta \varphi\|_{L^p(\omega^n)}\le C_1.
\end{split}
    \end{equation}
    Here $C_1$ depends on $(X,\omega)$, $H_0$ and $\eta$ and additionally on the choice of $p$.
(\ref{4.10}) implies that we have the bound $\sup_{t\in [\eta,1]}\|\nabla F\|_{L^p(\omega^n)}\le C_2$ for some $p>2n$. Therefore, the result of Chen-He \cite{CHComplex} gives a uniform bound of $\varphi(t)$ in $C^{2,\alpha}$ for $t\in [\eta,1]$ and uniform bounds (with the said dependence) can be obtained from bootstrapping using standard elliptic estimates.
    
\end{proof}

\subsection{The limiting metric}\label{sec:limit}

\begin{proof}[Proof of Theorem~\ref{thm:proper}]

Note that the pseudo-Calabi flow is invariant under the pullback by automorphism. Therefore, we can conclude that:
\begin{enumerate}
\item Each $\varphi_j(t)$ defined through (\ref{eq:gj}) solves the pseudo-Calabi flow given by (\ref{eq:normalized}) on the interval $[j,j+1]$.
\item The entropy $\mathcal H(\varphi_j(t))$ is uniformly bounded in $j$ and in $t\in [j,j+1]$.
\end{enumerate}
Therefore, we may apply Corollary \ref{cor:higher} to each $\varphi_j(t)$ (after translating the time interval from $[j,j+1]$ to $[0,1]$), to conclude that all the derivatives of $\varphi_j(t)$ are uniformly bounded for $j$ and $t\in [j+\frac{1}{2},j+1]$.

On the other hand, we may choose
 $t_j\in[j+3/4,j+1]$ so that
\[
 d(t_j)\le 10\int_j^{j+1}d(t)\,dt\longrightarrow0
\]
by finiteness of the total dissipation. After passing to a subsequence,
we have
\[
 (\varphi_j(t_j),P_j(t_j))\longrightarrow
 (\varphi_\infty,P_\infty)\quad\text{in } C^\infty(X).
\]
In particular $g_\infty=\omega+\ddc \varphi_\infty\ge C^{-1}\omega$,
and $F_j(t_j)$ converges uniformly to
$F_\infty=\log(g_\infty^n/\omega^n)$. The pressure equation passes
to the limit and gives
\begin{equation}\label{eq:limitpressure}
 \Delta_{g_\infty}P_\infty=\tr_{g_\infty}\theta-\bar S .
\end{equation}

The Poincar\'e constants at the chosen times are bounded by uniform
metric equivalence. Since $\frac{\partial \varphi}{\partial t}(t_j)$ has zero mean with respect
to $d\nu_j=g_j^n/V$, we have at time $t_j$
\[
 \int_X |F_j-P_j-\mathcal H(\varphi_j)|^2\,d\nu_j\le C d(t_j).
\]
The measures and the integrands converge uniformly in background
coordinates. Thus
\begin{equation}\label{eq:limitvolume}
 \log\frac{(\omega+\ddc \varphi_\infty)^n}{\omega^n}
 =P_\infty+\mathcal H(\varphi_\infty).
\end{equation}
In particular the logarithmic density differs from the pressure by
a constant.
Applying $\Delta_{g_\infty}$ to \eqref{eq:limitvolume} gives
\[
 \tr_{g_\infty}\theta-S_{g_\infty}
 =\Delta_{g_\infty}P_\infty
 =\tr_{g_\infty}\theta-\bar S .
\]
This proves the existence assertion.

For convergence, fix one sufficiently large $j$ in the subsequence.
Relative to the cscK metric $g_\infty$, the metric
$\sigma_j^*g(t_j)$ has potential $\varphi_j(t_j)-\varphi_\infty$
with arbitrarily small $C^{2,\nu'}$ norm. By the local stability
theorem of Chen and Zheng \cite[Theorem 8.4]{CZ}, the flow from this
metric converges smoothly and exponentially to a nearby cscK metric.
By uniqueness this flow is $\sigma_j^*g(t_j+t)$ for every $t\ge0$,
with the same $\sigma_j$ throughout. Pulling back by $\sigma_j^{-1}$
proves the assertion for the original flow.
\end{proof}

The same argument applies if the distance is bounded only along a
sequence, provided the corresponding pullbacks preserve the energy.

\begin{corollary}\label{cor:subsequence}
Let $\AM(\varphi(t))=0$. If
\[
 \liminf_{t\to\infty}d_1(0,\varphi(t))<\infty,
\]
then the flow converges smoothly and exponentially to a cscK metric.
The same conclusion holds if there are $T_j\to\infty$ and
$\sigma_j\in G$ preserving $\mathcal M$ such that
$d_1(0,\sigma_j\cdot\varphi(T_j))$ stays bounded.
\end{corollary}

\begin{proof}
Take $\sigma_j=\mathrm{id}$ in the first case. Put
$u_j=\sigma_j\cdot\varphi(T_j)$. By \cite[Proposition 5.5]{DR}
and \eqref{eq:Js}, $J_*(u_j)\le C$. By \eqref{eq:Jtheta},
\[
 \mathcal M(\varphi(T_j))=\mathcal M(u_j)
 =\mathcal H(u_j)-\mathcal J_\theta(u_j)\ge -C .
\]
Monotonicity gives the same lower bound along the entire trajectory.
Thus the total dissipation is finite. Keeping $\sigma_j$ fixed on
$[T_j,T_j+1]$, we obtain \eqref{eq:entropy} as in
Section~\ref{sec:energy}. The proof above applies on these intervals
without any restriction on the gaps between successive times.
\end{proof}

% Optional consequence of the finite time estimates.
\medskip
We have used an entropy bound on a whole time interval. In fact,
for a finite time estimate it suffices to bound the entropy at
the initial time.

\begin{corollary}[Regularization from an initial entropy bound]\label{cor:initialentropy}
Fix $H_0<\infty$ and $0<\tau<T$. Consider all smooth initial metrics
in $[\omega]$ with $\mathcal H(\varphi(0))\le H_0$. Normalize
$\AM(\varphi(t))=0$. There exist $C>0$ and $\alpha>0$ depending
only on $(X,\omega),H_0,\tau,T$ such that
\[
 C^{-1}\omega\le g(t)\le C\omega,\qquad
 \|\varphi(t)\|_{C^{2,\alpha}(X,\omega)}\le C,\qquad
 \tau\le t\le T .
\]
Moreover, if $[\omega]$ contains no cscK metric, there is a
$\delta=\delta(X,\omega,H_0,\tau)>0$ such that
\[
 \mathcal M(\varphi(0))-\mathcal M(\varphi(\tau))\ge\delta
 \quad\text{whenever}\quad
 \inf_{\sigma\in G}\mathcal H(\sigma\cdot\varphi(0))\le H_0 .
\]
Neither assertion requires a lower bound for the $K$-energy.
\end{corollary}

\begin{proof}
Write $u=\varphi-\sup_X\varphi$. For some fixed $a>0$, Jensen's
inequality with respect to $d\nu$ and the exponential integrability
used in Lemma~\ref{lem:osc} give
\[
 aJ_*\le a\int_X(-u)\,d\nu
 \le \mathcal H+\log\left(V^{-1}\int_X e^{-au}\omega^n\right)
 \le\mathcal H+C .
\]
Set $Y=\mathcal M+\lambda(1+J_*)$. By \eqref{eq:Jtheta}, for
$\lambda$ sufficiently large,
\[
 1+\mathcal H+J_*\le Y\le C(1+\mathcal H).
\]
Using \eqref{eq:action} and the bound for $|J_*'|$ in
Section~\ref{sec:energy}, we get
\[
 Y'\le-d(t)+\lambda\sqrt{(n+1)J_*d(t)}
 \le-\tfrac12d(t)+CY .
\]
Thus $\mathcal H$ is uniformly bounded on $[0,T+1]$.
Apply Proposition~\ref{prop:uniformzero} and Corollary~\ref{cor:higher}
on unit intervals with $\eta=\min\{\tau/2,1/4\}$.
The interior estimates in the proof of Theorem~\ref{thm:proper}
apply from time $2\eta$ on each such interval. This proves the
first assertion.

If the second assertion fails, choose a sequence with energy drops
tending to zero. Pull back each flow by a fixed automorphism so that
its initial entropy is at most $H_0+1$. This preserves the energy
drop by \eqref{eq:action}. Choose $t_j\in[\tau/2,\tau]$ with
$d_j(t_j)\le(2/\tau)\int_0^\tau d_j(t)\,dt\to0$. By the first
assertion and the pressure equation, the potentials and pressures
at these times are precompact in $C^{2,\alpha'}$ for some
$\alpha'>0$. The argument giving \eqref{eq:limitpressure} and
\eqref{eq:limitvolume} yields a smooth cscK metric, a contradiction.
\end{proof}

\subsection{Regularity of weak minimizers}\label{sec:weakmin}

Can we use the pseudo-Calabi flow to prove regularity of a weak
minimizer of the $K$-energy? This was one of the motivations for
asking whether the flow can start from a $C^{1,1}$ potential
\cite[Section~9]{CZ}. In fact, it suffices to run the flow for one
unit of time from smooth approximations of the minimizer.

Write $d\nu_u=\omega_u^n/V$. On potentials modulo constants consider
the Dirichlet distance \cite{CalZ}
\[
 d_D(u,v)=\inf_{\varphi}\int_0^1
 \left(\int_X|\partial\dot{\varphi}(s)|_{\omega_{\varphi_s}}^2
       \,d\nu_{\varphi_s}\right)^{1/2}ds ,\qquad \dot{\varphi}=\frac{\partial \varphi}{\partial s},
\]
where the infimum is over smooth paths of K\"ahler potentials from
$u$ to $v$ and $s\in [0,1]$ is the parameter along the path. For the Mabuchi distance $d_2$ the integrand in the
inner integral is $|\dot{\varphi}(s)|^2$ on the slice $\AM=0$.
For Aubin's functional $I(u,v)=\int_X(u-v)(d\nu_v-d\nu_u)$ we have
\begin{equation}\label{eq:dirichletdistance}
 \frac{2}{n+1}I(u,v)\le d_D(u,v)^2\le I(u,v).
\end{equation}
Indeed, the integral of the squared speed of $v+s(u-v)$ is
$I(u,v)$, by differentiating $\int_X(u-v)\,d\nu_{v+s(u-v)}$.
For the reverse bound write $J_{*,v}(u)=\AM(u)-\AM(v)-\int_X(u-v)d\nu_u$.
By \eqref{eq:Js} with reference metric $\omega_v$, the estimate of
Section~\ref{sec:energy} along any smooth path reads
\[
 \left|\frac d{ds}\sqrt{J_{*,v}(\varphi_s)+\varepsilon}\right|
 \le \frac{\sqrt{n+1}}2
 \left(\int_X|\partial\frac{\partial \varphi}{\partial t}_s|_{\omega_{\varphi_s}}^2
       \,d\nu_{\varphi_s}\right)^{1/2}.
\]
Integrating from $v$ to $u$ and letting $\varepsilon\downarrow0$
gives $4J_{*,v}(u)\le(n+1)d_D(u,v)^2$. Interchanging $u,v$ and
adding gives the lower bound in \eqref{eq:dirichletdistance}, since $J_{*,v}(u)+J_{*,u}(v)=I(u,v)$.

\begin{corollary}[Chen and Cheng {\cite[Theorem~5.1]{CChII}}]\label{cor:weakmin}
Every minimizer of the extended Mabuchi $K$-energy in the finite
energy space $\mathcal E^1$ is smooth and defines a cscK metric.
\end{corollary}
\begin{proof}
Let $u$ be such a minimizer and $m=\mathcal M(u)$. Normalize by
$\AM(u)=0$. Since $u$ has finite entropy, by Berman, Darvas and Lu
\cite[Theorem~3.2 and Proposition~4.4]{pcBDL} we can take smooth
K\"ahler potentials $a_j\to u$ in $d_1$ with
$\mathcal H(a_j)\to\mathcal H(u)$ and $\mathcal M(a_j)\to m$.
Run the flow $a_j(t)$ from $a_j$. By \eqref{eq:action},
\[
 d_D(a_j,a_j(t))^2\le t\int_0^t d_j(s)\,ds
 \le t\big(\mathcal M(a_j)-m\big),\qquad 0\le t\le1 .
\]
Choose $t_j\in[1/2,1]$ with $d_j(t_j)\le2(\mathcal M(a_j)-m)$.
By Corollary~\ref{cor:initialentropy} the metrics at $t_j$ are
uniformly equivalent to $\omega$. As in the proof of
Theorem~\ref{thm:proper}, a subsequence of $b_j=a_j(t_j)$ converges
in $C^{2,\alpha'}$ to a smooth cscK potential $b$.

It remains to see that $b=u$. By \eqref{eq:dirichletdistance},
$I(a_j,b_j)\to0$. Keeping just the term with $\omega_{b_j}^{n-1}$
in the mixed expression for $I$, we obtain
\[
 \int_X|\partial(a_j-b_j)|_\omega^2\,d\nu_0\le C I(a_j,b_j)\to0 .
\]
Since $a_j\to u$ in $L^1(\omega^n)$ by
\cite[Theorem~5.5 and Proposition~5.9]{pcD}, $u-b$ is constant.
The normalization gives $u=b$.
\end{proof}

\section{Proof strategy for Theorem \ref{thm:elliptic}}
The goal of this section is to explain the main ideas involved in the proof of Theorem \ref{thm:elliptic}, which is the main analytic input of this work. 

The main difficulty in the proof, as explained in the introduction, is the lack of uniform ellipticity (which needs to be independent of $A$) in the linear elliptic operator $\Delta_g$. One approach to deduce H\"older continuity is to obtain it from Harnack inequality. However, the standard assumptions needed for Harnack inequality will be a lower Ricci bound. Therefore, a natural idea will be to consider a "regularization" of a metric $g$ which possess Ricci lower bound. This motivates the definition of the following family of metrics: for $0<s\le 1$, we define:
\begin{equation}\label{eqn:regularized}
    \omega_s=\frac{g}{s}+dd^c\psi_s>0,\,\,\,s^n\omega_s^n=e^{\psi_s}\omega^n.
\end{equation}
Another motivation that leads to the family of metrics in (\ref{eqn:regularized}) is to consider the following normalized K\"ahler-Ricci flow:
\begin{equation}
    \partial_tg(t)=-\Ric(g(t))+\Ric(\omega),\,\,g(0)=g.
\end{equation}
We can write $g(t)=g+tdd^c\psi_t$, and we replace the $t$-derivative by the difference quotient $\frac{g(t)-g}{t}$, we then obtain that:
\begin{equation}
    dd^c \psi_t = dd^c \log \frac{g(t)^n}{\omega^n}.
\end{equation}
 Among other things, we are going to prove that $\omega_s$ given by (\ref{eqn:regularized}) has uniform lower Ricci bound, so that a lot of known results in geometric analysis can be applied. 

Next we explain the key steps that lead to a proof of Theorem \ref{thm:elliptic}. Throughout the rest of this paper, we are going to denote $B_s(x,R)$ to be the geodesic ball with center $x\in X$, radius $R>0$ under the metric $\omega_s$. We also denote $B_{\omega}(x,R)$ to be the geodesic ball under the reference metric $\omega$.

One of the crucial steps that lead to the continuity estimate of $Q$ in Theorem \ref{thm:elliptic} is the following oscillation decay estimate:
\begin{proposition}\label{prop:oscillation}
    For any $L\ge 1$, there exist $R>L$ and $\delta>0$ which depend on $L$, the bound $A$ and the background $(X,\omega)$, such that for any real-valued $g$-harmonic function $q$ on $B_s(x,R)$, one has:
    \begin{equation}
        \osc_{B_s(x,L)}q\le (1-\delta)\osc_{B_s(x,R)}q.
    \end{equation}
\end{proposition}
In order to get continuity estimate in terms of the reference metric $\omega$, we need to have control over the geometry of the family given by (\ref{eqn:regularized}). The key results that are needed for the proof are summarized as:
\begin{proposition}\label{prop:geometry}
    \begin{enumerate}
        \item For any $r>0$, there exists a constant $C>0$, which only depends on $r$, the bound $A$ and the background $(X,\omega)$, such that for any $0<s\le \frac{1}{2}$ and any $x\in X$, one has:
        \begin{equation}
            \diam_{\omega}^2B_s(x,r)\le \frac{C}{|\log s|},\,\,\,B_{\omega}(x,C^{-1}s^{\frac{n}{2}}r)\subset B_s(x,r).
        \end{equation}
        \item (Engulfing property between two parameters) There exists $L_0\ge 1$ such that for any $L\ge 1$, there exists $M(L)\ge 2$ with 
        \begin{equation}
            B_s(x,L)\subset B_{M(L)s}(x,L_0),\text{ whenever $M(L)s\le 1$}.
        \end{equation}
        Here $L_0$ depends only on the bound $A$ and the background $(X,\omega)$, and $M(L)$ additionally depends on the choice of $L$.
    \end{enumerate}
\end{proposition}

Now we present the proof of Theorem \ref{thm:elliptic} using Proposition~\ref{prop:oscillation} and \ref{prop:geometry}.
\begin{proof}[Proof of Theorem~\ref{thm:elliptic}]
The first step will be to localize to a coordinate chart, which is made possible thanks to Proposition \ref{prop:geometry}. Indeed, we may choose finitely many pairs of concentric holomorphic coordinate balls $U_i'\Subset U_i$ such that $U_i'$ cover $X$ and each coordinate chart extends past $\bar{U}_i$. Moreover, we can assume that on a neighborhood of each $\bar{U}_i$ one can choose $b_i$ so that $dd^cb_i=\beta$. Let $x_0\in X$, our goal will be to show that $\osc_{B_{\omega}(x_0,r)}Q\le Cr^{\gamma}$. We choose $i_0$ such that  $x_0\in U_{i_0}'$. We see that 
\begin{equation*}
    \Delta_gq=0,\,\,q=Q-b_{i_0},\text{ on a neighborhood of $\bar{U}_{i_0}$}
\end{equation*}
Moreover, we can assume that $|q|\le A'$ on $\bar{U}_{i_0}$ for some $A'>0$ depending only on $A$, $\beta$ and the background $(X,\omega)$.

Using Proposition \ref{prop:geometry}, part (1), we can find $s_*$ sufficiently small such that 
\begin{equation*}
    B_t(x_0,L_0)\subset U_{i_0},\,\,0<t\le s_*.
\end{equation*}
Here $L_0$ is the constant given by Proposition \ref{prop:geometry}. Let $R_0>L_0$, $\delta_0>0$ be the constants given by Proposition~\ref{prop:oscillation} with $L=L_0$. Let $M_0 \ge 2$ be the constant given by Proposition \ref{prop:geometry} part (2), after choosing $L=R_0$. From Proposition \ref{prop:geometry} and \ref{prop:oscillation}, we can conclude that:
\begin{equation}\label{5.7New}
    B_s(x_0,R_0)\subset B_{M_0s}(x_0,L_0),\,\,\osc_{B_s(x_0,L_0)}q\le (1-\delta_0)\osc_{B_s(x_0,R_0)}q,\,\text{ as long as $M_0s\le s_*$}.
\end{equation}
Let $0<s<s_*$ and let $J_0$ be the largest integer $j$ such that $s M_0^j\le s_*$. For $0 \le j < J_0$, (\ref{5.7New}) gives:
\begin{equation*}
    \osc_{B_{sM_0^j}(x_0,L_0)}q\le (1-\delta_0)\osc_{B_{sM_0^j}(x_0,R_0)}q\le (1-\delta_0)\osc_{B_{sM_0^{j+1}}(x_0,L_0)}q.
\end{equation*}
Iterating, we obtain that:
\begin{equation*}
    \osc_{B_s(x,L_0)}q\le (1-\delta_0)^{J_0}\osc_{B_{s M_0^{J_0}}(x,L_0)}q\le 2(1-\delta_0)^{J_0}A'.
\end{equation*}
Using that $sM_0^{J_0}\le s_*<sM_0^{J_0+1}$, we obtain that 
\begin{equation}\label{eqn:5.8New}
\osc_{B_s(x_0,L_0)}q\le Cs^{\gamma},
\end{equation}
where $\gamma=-\log(1-\delta_0)/\log M_0$ depends only on $A$ and $(X,\omega)$, and $C$ may also depend on $\beta$.

By Proposition \ref{prop:geometry}, part (1), we have 
\begin{equation*}
    \osc_{B_{\omega}(x_0,C^{-1}s^{\frac{n}{2}}L_0)}q\le \osc_{B_s(x_0,L_0)}q\le Cs^{\gamma}.
\end{equation*}
This proves the H\"older continuity of $q$ on $\bar{U}_{i_0}$. On the other hand, $q$ and $Q$ differs by a smooth function $b_{i_0}$ on $\bar{U}_{i_0}$, this also proves the H\"older estimate of $Q$.
\end{proof}

Now it only remains to establish Proposition~\ref{prop:oscillation} and \ref{prop:geometry}, which we will carry out in the next two sections. 

\section{The geometry of the regularized family of metrics}
The goal of this section will be to establish the geometric properties of the family of metrics $\omega_s$ defined by (\ref{eqn:regularized}) and prove Proposition \ref{prop:geometry}.

In the following, we denote:
\begin{equation*}
    d\mu=g^n,\,\,d\mu_s=s^n\omega_s^n=e^{\psi_s}\omega^n,\,\,V_s(x)=\mu(B_s(x,1)).
\end{equation*}
\subsection{Ricci lower bound and its consequences}
The very first thing we are going to establish is the Ricci lower bound for $\omega_s$. More precisely, we have:
\begin{lemma}\label{lem:comparison}
    Let $\psi_s$, $\omega_s$ be defined by (\ref{eqn:regularized}). then we have:
    \begin{enumerate}
        \item $|\psi_s|\le A$. Here $A>0$ is given by Theorem \ref{thm:elliptic}. 
        \item For some $C_1>0$, one has $C_1^{-1}\mu\le \mu_s\le C_1\mu$.
        \item For some $C_2>1$, one has 
        \begin{equation*}
            \tr_{\omega_s}\omega\le C_2,\,\,\,Ric(\omega_s)=Ric(\omega)+\frac{g}{s}-\omega_s\ge \frac{g}{s}-C_2\omega_s.
        \end{equation*}
    \end{enumerate}
    The constants $C_1,\,C_2$ above depend only on the bound $A>0$ and the background $(X,\omega)$.
\end{lemma}
\begin{proof}
    At a maximum of $\psi_s$ we have $\omega_s\le g/s$, and the reverse inequality holds at a minimum. By \eqref{eqn:regularized} and the bound on $\log(g^n/\omega^n)$, we obtain $|\psi_s|\le A$ and $\mu_s\asymp\mu$. Taking $-dd^c\log$ of the volume ratio in \eqref{eqn:regularized} gives
\[
 \Ric(\omega_s)=\Ric(\omega)-dd^c \psi_s
 =\Ric(\omega)+g/s-\omega_s\ge g/s-\omega_s-C_0\omega .
\]
Since $\omega\le(\tr_{\omega_s}\omega)\,\omega_s$, we have the pointwise bound $\Ric(\omega_s)\ge-(1+C_0\tr_{\omega_s}\omega)\,\omega_s$. We apply the Chern--Lu inequality \cite{Chern,Lu} to the identity map from $(X,\omega_s)$ to $(X,\omega)$, as in \cite[Proposition~7.1]{JMR}. The upper bound for the bisectional curvature of $\omega$ then gives
\[
 \Delta_{\omega_s}\log(\tr_{\omega_s}\omega)
 \ge-1-C_1\tr_{\omega_s}\omega .
\]
Put $f_s=\varphi+s\psi_s$. Since $s\omega_s=\omega+dd^cf_s$, we have $\Delta_{\omega_s}f_s=ns-\tr_{\omega_s}\omega$. Thus
\[
 \Delta_{\omega_s}\bigl(\log(\tr_{\omega_s}\omega)-(C_1+1)f_s\bigr)
 \ge \tr_{\omega_s}\omega-1-(C_1+1)ns .
\]
At a maximum point $x_0$ of the expression in parentheses, $(\tr_{\omega_s}\omega)(x_0)\le1+(C_1+1)ns$. Hence
\[
 \sup_X\tr_{\omega_s}\omega
 \le (\tr_{\omega_s}\omega)(x_0)\exp\bigl((C_1+1)\osc_Xf_s\bigr)
 \le C .
\]
Substituting $\omega\le C\omega_s$ in the Ricci identity proves part (3) of Lemma~\ref{lem:comparison}.
\end{proof}

As direct consequences, we deduce that:
\begin{corollary}\label{cor:6.2New}
\begin{enumerate}
    \item Let $C_2>1$ be the constant given by Lemma \ref{lem:comparison}, then for any $r>0$, one has:
    \begin{equation*}
        B_s(x,r)\subset B_{\omega}(x,C_2r).
    \end{equation*}
    \item For any fixed $r>0$, there exists $C_r>0$, such that:
    \begin{equation*}
        C_r^{-1}V_s(x)\le \mu(B_s(x,r))\le C_rV_s(x).
    \end{equation*}
\end{enumerate} 
\end{corollary}
\begin{proof}
    The first part comes from the estimate that $\tr_{\omega_s}\omega\le C_2$. It implies that for any $x\in X$ and $V\in T_xX$, one has $|V|_{\omega}\le \sqrt{C_2}|V|_{\omega_s}$. This implies $d_{\omega}(x,y)\le \sqrt{C_2}d_s(x,y)$. So (1) follows. The second part essentially follows from Bishop-Gromov comparison theorem. Indeed, using the Ricci lower bound for $\omega_s$, we can conclude that $r\mapsto \frac{\mu_s(B_s(x,r))}{\lambda(r)}$ is monotone non-increasing, where $\lambda(r)$ is the volume of a ball with radius $r$ in the space of constant sectional curvature $-\frac{C_2}{2n-1}$. Therefore, one has
\begin{equation*}
    C_{1,r}^{-1}\mu_s(B_s(x,1))\le \mu_s(B_s(x,r))\le C_{1,r}\mu_s(B_s(x,1)).
\end{equation*}
Lemma~\ref{lem:comparison}, part (2), allows us to replace $\mu_s$ by $\mu$ in the preceding inequality.
\end{proof}

Another consequence that we can observe is that:
\begin{lemma}
There is a constant $C>0$ depending only on the bound $A$ and the background $(X,\omega)$, such that for any $x\in X$, $r>0$ and $0<s\le \frac{1}{2}$ one has:
\begin{equation*}
 B_{\omega}(x,C^{-1}s^{\frac{n}{2}}r)\subset B_s(x,r).
\end{equation*}
\end{lemma}
\begin{proof}
From the equation $s^n\omega_s^n\asymp \omega^n$ and that $\omega_s\ge c\omega$ we can obtain that $\omega_s\le Cs^{-n}\omega$. This would translate to that for any $x\in X$ and $V\in T_xX$ one has $|V|_{\omega_s}\le Cs^{-\frac{n}{2}}|V|_{\omega}$. So that we would have $d_s(x,y)\le Cs^{-\frac{n}{2}}d_{\omega}(x,y)$ and the conclusion follows. 
\end{proof}
Note that this is the second half of Proposition \ref{prop:geometry}, part (1).

\subsection{Poincar\'e inequalities}
Another consequence that follows from lower Ricci bound will be the following local version of Poincar\'e inequality:

\begin{lemma}[Local Poincar\'e inequality]\label{lem:local-poincare}
For every $R>0$ there exists a constant $C_R$ such that for $p=1,2$, $x\in X$, $0<s\le1$, $0<r\le R$ and every locally Lipschitz real function $w$ on $B_s(x,3r)$, we have
\begin{equation}\label{eq:poincare}
 \int_{B_s(x,r)}|w-w_B|^p\,d\mu_s
 \le C_R r^p\int_{B_s(x,3r)}|\partial w|_{\omega_s}^p\,d\mu_s ,
\end{equation}
where $w_B$ is the $\mu_s$-average of $w$ on $B_s(x,r)$, namely $w_B=\frac{1}{\mu_s(B_s(x,r))}\int_{B_s(x,r)}wd\mu_s$. Here $C_R$ depends only on $R$, the bound $A$ and the background $(X,\omega)$. Note that we don't need to assume a lower bound for $V_s(x)$.
\end{lemma}

\begin{proof}
This inequality is a special case Hassannezhad,
Kokarev and Polterovich \cite[Proposition~2.1]{HKP} when $p=1,\,2$, applied to $\omega_s$.
\end{proof}

We wish to use the above local Poincare\'e inequality to derive a similar inequality for the metric $\frac{g}{s}$. For the rest of this subsection, we denote $h=\frac{g}{s}$ and define:
\begin{equation*}
    d\nu=\frac{h^n}{\int_{B_s(x,1)}h^n}=\frac{d\mu}{V_s(x)}.
\end{equation*}
Note that one has $1\le \nu(B_s(x,r))\le C_r$, where $\le C_r$ part follows from Corollary \ref{cor:6.2New}. 
We wish to establish the following version of Poincar\'e inequality for the metric $h$:
\begin{lemma}\label{lem:Poincare-g}
    For any $r\ge 1$, there exists a constant $C_r>0$, such that for any smooth real-valued function $w$ on $B_s(x,5r)$, one has 
    \begin{equation*}
        \inf_{b\in \mathbb{R}}\int_{B_s(x,r)}|w-b|d\nu\le C_r\bigg(\int_{B_s(x,5r)}|\partial w|^2_hd\nu\bigg)^{\frac{1}{2}}.
    \end{equation*}
    Here $C_r$ depends on $r$, the bound $A$ and the background $(X,\omega)$.
\end{lemma}
\begin{proof}
    First we claim that one has the following estimate:
    \begin{equation}\label{eqn:trace}
        \int_{B_s(x,3r)}\tr_{\omega_s}(g/s)d\mu_s\le C_{1,r}V_s(x).
    \end{equation}
    Here $C_{1,r}$ has the same dependence as claimed in the lemma. Assuming ((\ref{eqn:trace}), we may use Lemma \ref{lem:local-poincare} with $p=1$ to obtain that:
    \begin{equation*}
    \begin{split}
        &\int_{B_s(x,r)}|w-w_B|d\mu_s\le C_r\int_{B_s(x,3r)}|\partial w|_{\omega_s}d\mu_s\le C_r\int_{B_s(x,3r)}(\tr_{\omega_s}(g/s))^{\frac{1}{2}}|\partial w|_{\frac{g}{s}}d\mu_s\\
        &\le C_r\big(\int_{B_s(x,3r)}\tr_{\omega_s}(g/s)d\mu_s\big)^{\frac{1}{2}}\cdot \big(\int_{B_s(x,3r)}|\partial w|^2_{g/s}d\mu_s\big)^{\frac{1}{2}}\le C_{2,r}V_s(x)^{\frac{1}{2}}\big(\int_{B_s(x,3r)}|\partial w|^2_{g/s}d\mu_s\big)^{\frac{1}{2}}.
        \end{split}
    \end{equation*}
    Next we use the volume comparability from Lemma \ref{lem:comparison}: $d\mu_s\asymp d\mu = V_s(x)d\nu$, the result then follows.

    Now it only remains to establish (\ref{eqn:trace}). For this we take a $d_s$-Lipschitz cut-off function $\eta$ which equals 1 on $B_s(x,4.5r)$, and supported on $B_s(x,5r)$ with $|\partial \eta|_{\omega_s}\le C_r$. We multiply the following identity by $\eta^2(\psi_s-\sup_X\psi_s)$ on both sides:
    \begin{equation}\label{eqn:id}
        \Delta_{\omega_s}\psi_s=n-tr_{\omega_s}h.
    \end{equation}
    We see that after integration by parts:
    \begin{equation}\label{eqn:6.4N}
    -\int_X\eta^2|\partial \psi_s|^2_{\omega_s}d\mu_s-\int_X2\eta(\psi_s-\sup_X\psi_s)\langle\partial \eta,\partial \psi_s\rangle_{\omega_s}d\mu_s\ge \int_Xn\eta^2(\psi_s-\sup_X\psi_s)d\mu_s.
 \end{equation}
 We estimate the right hand side of (\ref{eqn:6.4N}) using that $|\psi_s|\le A$ and obtain that
 \begin{equation*}
     \int_Xn\eta^2(\psi_s-\sup_X\psi_s)d\mu_s\ge -2A\int_Xn\eta^2d\mu_s\ge -2An\mu_s(B_s(x,5r))\ge -C_rV_s(x).
 \end{equation*}
 On the other hand,
 \begin{equation*}
 \begin{split}
     &|\int_X2\eta(\psi_s-\sup_X\psi_s)\langle\partial \eta,\partial \psi_s\rangle_{\omega_s}d\mu_s|\le 4A\int_X\eta|\partial \eta|_{\omega_s}|\partial \psi_s|_{\omega_s}d\mu_s\\
     &\le \frac{1}{2}\int_X\eta^2|\partial \psi_s|^2_{\omega_s}d\mu_s+8A^2\int_X|\partial \eta|^2_{\omega_s}d\mu_s\le \frac{1}{2}\int_X\eta^2|\partial \psi_s|^2_{\omega_s}d\mu_s+C\mu_s(B_s(x,5r)).
     \end{split}
 \end{equation*}
 Therefore, we obtain that:
 \begin{equation}\label{eqn:6.5New}
     \int_{X}\eta^2|\partial\psi_s|^2_{\omega_s}d\mu_s\le C_r'V_s(x).
 \end{equation}
 Then we multiply (\ref{eqn:id}) by $\eta^2$ and integrate by parts, and we obtain:
 \begin{equation*}
     -\int_X2\eta\langle \partial \eta,\partial \psi_s\rangle_{\omega_s}d\mu_s=\int_Xn\eta^2d\mu_s-\int_X\eta^2tr_{\omega_s}hd\mu_s.
 \end{equation*}
 One can see that $\int_Xn\eta^2d\mu_s\le C_rV_s(x)$, and 
 \begin{equation*}
     |\int_X2\eta\langle \partial \eta,\partial \psi_s\rangle_{\omega_s}d\mu_s|\le \int_X\eta^2|\partial \psi_s|^2_{\omega_s}d\mu_s+\int_X|\partial \eta|^2_{\omega_s}d\mu_s\le C_r''V_s(x).
 \end{equation*}
 In the above we used (\ref{eqn:6.5New}), which implies that:
 \begin{equation*}
     \int_X\eta^2tr_{\omega_s}hd\mu_s\le C_rV_s(x),
 \end{equation*}
 which implies (\ref{eqn:trace}).
\end{proof}
\subsection{Comparison with the background metric and between adjacent parameters}
The first observation we make is that:
\begin{lemma}
    Part (2) of Proposition \ref{prop:geometry} implies the diameter estimate in part (1). 
\end{lemma}
\begin{proof}
 Let $L_0$ be as in Proposition~\ref{prop:geometry}, part (2). We first prove $\diam_\omega^2 B_s(x,L_0)\le C/|\log s|$. For $M(L)^2s\le1/2$, part (2) then gives
\[
\diam_\omega^2 B_s(x,L)\le\diam_\omega^2 B_{M(L)s}(x,L_0)\le\frac{C}{|\log(M(L)s)|}\le\frac{2C}{|\log s|}.
\]
For the remaining scales use $\diam_\omega X$. To prove the estimate at radius $L_0$, we claim that for each $L>4L_0+1$,
 \begin{equation}\label{Claim:6.6}
     \diam_{\omega}^2 B_s(x,L_0)\le C(\varphi(z)-m_s+s),\text{ for any $z\in B_s(x,L_0)$ and $m_s=\inf_{B_s(x,L)}\varphi$.}
 \end{equation}
 Assume that (\ref{Claim:6.6}) holds, and let $0<s\le \frac{1}{2}$. Put $M=M(L)$, which is the constant such that $B_s(x,L)\subset B_{M(L)s}(x,L_0)$. We also define $s_j=M^js$. As long as $s_{j+1}\le 1$ we would have, from part (2) of Proposition \ref{prop:geometry}:
 \begin{equation*}
 B_s(x,L_0)\subset B_s(x,L)\subset B_{s_1}(x,L_0)\subset B_{s_1}(x,L)\subset B_{s_2}(x,L_0)\cdots B_{s_j}(x,L)\subset B_{s_{j+1}}(x,L_0).
 \end{equation*}
 We wish to apply (\ref{Claim:6.6}) at the scale $s_{j+1}$ and obtain that for any $z\in B_{s_{j+1}}(x,L_0)$, one has:
 \begin{equation*}
\diam_{\omega}^2 B_s(x,L_0)\le \diam^2_{\omega} B_{s_{j+1}}(x,L_0)\le C(\varphi(z)-m_{s_{j+1}}+s_{j+1}), \text{ where $m_{s_{j+1}}=\inf_{B_{s_{j+1}}(x,L)}\varphi$.}
 \end{equation*}
 Taking infimum over $z\in B_{s_j}(x,L)\subset B_{s_{j+1}}(x,L_0)$, we see that:
 \begin{equation}\label{6.7New}\diam^2_{\omega}B_s(x,L_0)\le C(m_{s_j}-m_{s_{j+1}}+s_{j+1}).
 \end{equation}
 Now we sum up (\ref{6.7New}) for $0\le j\le J-1$ where $J$ is the largest integer with $M^Js\le 1$, we would get that:
 \begin{equation*}
     J\diam^2_{\omega} B_s(x,L_0)\le C(2A+\frac{M}{M-1}).
 \end{equation*}
 Note that $J\asymp |\log s|$, so the result follows. 

 Now it only remains to establish (\ref{Claim:6.6}). We are going to prove it in the following lemma.
  \end{proof}

\begin{lemma}
    For $L_0\ge 1$ and $L> 4 L_0 + 1$, there exists a constant $C>0$ depending only on $L$, the bound $A$ and the background $(X,\omega)$, such that 
    \begin{equation*}
        \diam^2_{\omega} B_s(x,L_0)\le C(\varphi(z)-m_s+s),\,\text{ for any $z\in B_s(x,L_0)$ and $m_s=\inf_{B_s(x,L)}\varphi$.}
    \end{equation*}
\end{lemma}
\begin{proof}
    At each $a\in X$ choose a local potential $\rho_a$ with
$\ddc \rho_a=\omega$, $\rho_a(a)=0$ and
$\rho_a\ge c\,d_\omega(a,\cdot)^2$ on a background ball of uniform
radius. To do this, subtract the constant and the pluriharmonic
Taylor terms through degree two from a smooth potential in a fixed
finite atlas, and then shrink the charts. By part (1) of Corollary \ref{cor:6.2New} there is
$r_0>0$ independent of $s$ such that for $a\in B_s(x,3L_0)$ the ball
$B_s(a,4r_0)$ lies in this potential chart and in $B_s(x,L)$.
On this ball
\[
 w=\varphi-m_s+s(\psi_s+A+1)+\rho_a>0,\qquad \Delta_{\omega_s}w=ns .
\]
The local Harnack inequality gives, for $d_s(a,b)\le r_0$,
\begin{equation}\label{eq:link-2}
 \varphi(b)-m_s+s+d_\omega(a,b)^2
 \le D\big(\varphi(a)-m_s+s\big)
\end{equation}
with $D\ge1$ uniform. Here we have observed that the function $w+ns((2r_0)^2-\xi^2)$ is positive harmonic on the product
ball of radius $2r_0$ about $(a,0)$ in $(X,\omega_s)\times\mathbb R$. Here $\xi$ is a coordinate on $\mathbb R$.
Apply the Cheng--Yau estimate \cite{CY} to $w+ns((2r_0)^2-\xi^2)$. We can get (\ref{eq:link-2}).

For $z,p\in B_s(x,L_0)$, a minimizing $d_s$-geodesic from $z$ to $p$
has length at most $2L_0$ and stays in $B_s(x,3L_0)$. Divide it into
at most $N=1+\lceil2L_0/r_0\rceil$ segments of length at most $r_0$.
Denote each segment as $[z_i,z_{i+1}]$ with $p=z_0$ and $z=z_N$. Use \eqref{eq:link-2} successively, centering the potential at the start
of each segment. We can estimate that:
\begin{equation}
\begin{split}
&d_{\omega}(z_i, z_{i+1})^2  \le \varphi(z_i)- m_s + s + d_{\omega}(z_i, z_{i+1})^2 \le D (\varphi(z_{i+1})- m_s + s) \\
&\le D^2(\varphi(z_{i+2})-m_s+s)\le \ldots \le D^{N-i}(\varphi(z)- m_s + s) \le D^N (\varphi(z)- m_s + s)
\end{split}
\end{equation}

As a result, the displacement of each segment with respect to $\omega$  is at most
$D^{N/2}(\varphi(z)-m_s+s)^{1/2}$. Summing the displacements and varying
$p$ proves \eqref{Claim:6.6}.
\end{proof}

Next we need to establish part (2) of Proposition \ref{prop:geometry}. For this we need to study the family of linear elliptic operators:
\begin{equation*}
    L_s(u)=u-s\Delta_gu.
\end{equation*}
We observe that:
\begin{lemma}\label{lem:6.8N}
    \begin{enumerate}
        \item For any smooth function $f$ on $X$, there is a unique solution $u$ such that $L_s(u)=f.$ We denote the solution $u=G_s(f).$
        \item $G_s(1)=1.$
        \item If $f\ge 0$ then $G_s(f)\ge 0$.
    \end{enumerate}
\end{lemma}
\begin{proof}
    The operator $L_s=I-s\Delta_g$ is self-adjoint and strictly positive. Fredholm theory and elliptic regularity give a unique smooth solution for every smooth right-hand side. The remaining assertions follow from the maximum principle. Assume that $u-s\Delta_gu\ge 0$, then $u$ cannot have a negative minimum. Likewise, if $u-s\Delta_gu\le 0$, then $u$ cannot have a positive maximum. 
\end{proof}
As a consequence, we see that $|G_sf(x)|\le \|f\|_{L^{\infty}}$ for any smooth real-valued function $f$
. By density, $f\mapsto G_sf(x)$ extends uniquely to a bounded positive linear functional on $C(X,\mathbb{R})$. The Riesz representation theorem gives a unique positive Radon measure $\pi_s^x$ on $X$ such that 
\begin{equation}\label{eqn:GSf}
    G_sf(x)=\int_Xf(y)d\pi_s^x(y),\,\,f\in C(X,\mathbb{R}).
\end{equation}
Since $G_s1(x)=1$ for all $x\in X$, $\pi_s^x$ is a probability measure. Let $f$ be a bounded Borel function, we define $G_sf$ using (\ref{eqn:GSf}). Put:
\begin{equation*}
    D_s(x,y)=\sup_{0\le f\le 1}|G_sf(x)-G_sf(y)|.
\end{equation*}
We observe that:
\begin{lemma}\label{lem:monotone}
    For $0<t<s\le 1$, for any $x,\,y\in X$, one has $D_s(x,y)\le D_t(x,y).$
\end{lemma}
\begin{proof}
    This follows from the so-called resolvent identity:
    \begin{equation}\label{eqn:6.11N}
        G_s(f)=G_t\big[\frac{t}{s}f+(1-\frac{t}{s})G_s(f)],\,\,0<t<s\le 1.
    \end{equation}
    Once we have (\ref{eqn:6.11N}), let $0\le f\le 1$, from Lemma \ref{lem:6.8N}, we would have $0\le G_s(f)\le 1$, therefore, $\frac{t}{s}f+(1-\frac{t}{s})G_s(f)\in [0,1]$, so that the result follows. 
    To see (\ref{eqn:6.11N}), put $u=G_s(f)$ so that $\Delta_gu=\frac{u-f}{s}$ and $L_t(u)=(1-\frac{t}{s})u+\frac{t}{s}f$.
\end{proof}

We denote $d\lambda=g^n$ and we assume for now that $g$ is a smooth metric (but we do not impose any additional bounds other than assumed in Theorem \ref{thm:elliptic}). Next we wish to show that:
\begin{lemma}\label{lem:common}
    \begin{enumerate}
        \item For each $x\in X$, $0<s\le 1$, the measure $d\pi_s^x(z)$ is represented by a density function which we denote as $p_s(x,z)d\lambda(z).$
        \item Denote $m_{x,y}=\min(p_s(x,z),p_s(y,z))d\lambda(z)$ to be the common part measure of $\pi_s^x$ and $\pi_s^y$, then $D_s(x,y)=1-m_{x,y}(X).$
    \end{enumerate}
\end{lemma}
\begin{proof}
    For each fixed smooth $g$, we know from the elliptic $W^{2,p}$ estimate and Sobolev embedding:
    \begin{equation*}
        |G_sf(x)|\le \|G_sf\|_{L^{\infty}}\le C(g,s,r)\|f\|_{L^r},\,\,n<r<\infty.
    \end{equation*}
    In particular, $f\mapsto G_sf(x)$ defines a bounded linear functional on $L^r$, hence $d\pi_s^x(z)$ is represented by a function in $L^{r'}$ with $r'=\frac{r}{r-1}$. This proves (1).

    To prove (2), we first note that:
\begin{equation*}
    G_sf(x)-G_sf(y)=\int_Xf(z)(p(x,z)-p(y,z))d\lambda(z).
\end{equation*}
Therefore, we see that:
\begin{equation*}
\begin{split}
    &D_s(x,y)=\sup_{0\le f\le 1}|\int_Xf(z)(p_s(x,z)-p_s(y,z))d\lambda(z)|\\
    &=\max\big(\int_X(p_s(x,z)-p_s(y,z))_+d\lambda(z),\int_X(p_s(y,z)-p_s(x,z))_+d\lambda(z)\big)\\
    &=1-\int_X\min(p_s(x,z),p_s(y,z))d\lambda(z).
    \end{split}
\end{equation*}
From the first to the second line, one can take $f(z)=\chi_{\{p_s(x,z)>p_s(y,z)\}}$ and $\chi_{\{p_s(x,z)<p_s(y,z)\}}$. From the second line to the last line, we note that $(p_s(x,z)-p_s(y,z))_+=p_s(x,z)-\min(p_s(x,z),p_s(y,z))$ and $\int p_s(x,z)d\lambda(z)=1$.
\end{proof}

we can write $d\pi_s^x(z)=p_s(x,z)d\lambda$, so that:

Therefore, $1-D_s(x,y)$ is exactly the mass of the common part of the two measures $\pi_s^x,\,\pi_s^y$. 

Self-adjointness gives:
\begin{equation*}
    L_{s,z}(p_s(x,z))=\delta_x,\text{ in the sense of distribution with respect to $d\lambda$}.
\end{equation*}
Here $L_{s,z}$ indicates that the differential operator is taken with respect to the $z$ variable. 
Moreover, from self-adjointness of $L_s$, one has $p_s(x,z)=p_s(z,x)$. From the strong maximum principle, we would have $p_s(x,z)>0$ for $x\neq z$ (since $L_{s,z}(p_s(x,z))=0$ on $x\neq z$ and $p_s\ge 0$). Therefore one should expect $D_s(x,y)<1$. Also since $\pi_t^x$ is a probability measure, one should expect $\lim_{R\rightarrow \infty}\pi_t^x(B_s(x,R))=1$ for any $0<t\le s\le 1$.
The tricky part is to make the above estimates uniform among all metrics $g$ considered in Theorem \ref{thm:elliptic}, and we need the following estimates:

\begin{lemma}\label{lem:overlap}
\begin{enumerate}
    \item For every $L>0$, there exists $\delta(L)>0$ small enough, $C(L)>0$ large enough, such that for every $x,\,y\in X$ with $d_t(x,y)\le L$ and $0<t\le s\le1$, one has
\begin{equation}\label{eq:overlap}
 D_s(x,y)\le1-\delta(L).
\end{equation}
\item For every $\varepsilon>0$ there exists $K(\varepsilon)$ such that
\begin{equation}\label{eq:tight}
 \pi_t^x(B_s(x,K(\varepsilon)))\ge1-\varepsilon
 \qquad (0<t\le s\le1).
\end{equation}
Here $K(\varepsilon)$ depends only on $\varepsilon$, the bound $A$ and the background $(X,\omega)$.
\item Assume that $d_t(x,y)\le L$, then $d_s(x,y)\le C(L)$ for any $t\le s\le 1$ where $C(L)$ depends only on the choice of $L$, the bound $A$ and the background $(X,\omega)$.
\end{enumerate}
\end{lemma}
We first explain how to use Lemma \ref{lem:overlap} to prove Proposition \ref{prop:geometry}, part (2).
\begin{proof}
    (of Proposition \ref{prop:geometry}, part (2), using Lemma \ref{lem:overlap}) Let $L\ge 1$ and $x\in X$. Let $y\in X$ and $d_s(x,y)\le L$. We first claim that there exists a large enough constant $M(L)$ such that $D_{M(L)s}(x,y)\le \frac{1}{2}$ whenever $M(L)s \le 1$, where the choice of $M(L)$ depends only on $L$, the bound $A$ and the background $(X,\omega)$.

    We first use the claim as well as Lemma \ref{lem:overlap} to finish the proof. First we choose $\ep=\frac{1}{10}$ in Lemma \ref{lem:overlap}, part (2), and let $K>0$ be the constant given there corresponding to $\ep=\frac{1}{10}$, so that we would have (with $r=M(L)s$ and we assume $0<r\le 1$):
    \begin{equation*}
        \pi_r^x(B_r(x,K))\ge \frac{9}{10},\,\,\pi_r^y(B_r(y,K))\ge \frac{9}{10}.
    \end{equation*}
    On the other hand, by taking $f=\chi_{B_r(y,K)}$, we see that:
    \begin{equation*}
        \frac{1}{2}\ge D_r(x,y)\ge \pi_r^y(B_r(y,K))-\pi_r^x(B_r(y,K)).
    \end{equation*}
    If $B_r(x,K)\cap B_r(y,K)=\emptyset$, then we would have $\pi_r^x(B_r(y,K))\le 1-\pi_r^x(B_r(x,K))\le \frac{1}{10}$.
    This would give $\frac{1}{2}\ge D_r(x,y)\ge \pi_r^y(B_r(y,K))-\pi_r^x(B_r(y,K))\ge \frac{9}{10}-\frac{1}{10}$, which is a contradiction. Therefore, we have $B_r(x,K)\cap B_r(y,K)\neq \emptyset$. This would imply $d_r(x,y)\le 2K$. So we can choose $L_0=2K$ in Proposition \ref{prop:geometry}, part (2).

    Now it only remains to establish the claim. We proceed by showing that there exists $\delta'(L)>0$ such that
    \begin{equation}\label{eqn:6.14N}
        D_{2t}(x,y)\le D_t(x,y)-\delta'(L),\text{ as long as $D_{t}(x,y)\ge \frac{1}{2}$, $t\ge s$ and $2t \le 1$.}
    \end{equation}
    Indeed, if $D_{s}(x,y)\le \frac{1}{2}$, then by Lemma \ref{lem:monotone} we would have $D_{M(L)s}(x,y)\le D_s(x,y)\le \frac{1}{2}$ as long as $M(L)\ge 1$ so it is trivial in this case. From (\ref{eqn:6.14N}), we see that $D_{2^Ns}(x,y)\le D_s(x,y)-2^N\delta'(L)$ as long as $D_{2^{N-1}s}(x,y)\ge \frac{1}{2}$. Since we always have $0\le D_s\le 1$ in any case, we see that $D_{2^{N-1}s}(x,y)\le \frac{1}{2}$ for large enough $N$, where $N$ has the said dependence.

    To prove (\ref{eqn:6.14N}), we subtract the common part $m_{x,y}$ from $\pi_{t}^x$ and $\pi_{t}^y$ to obtain two positive measures $\alpha_1\le\pi_t^x$ and $\alpha_2\le\pi_t^y$, each of mass $m$. The measure $\Pi=\alpha_1\otimes\alpha_2/m$ on $X\times X$ has total mass $m$ and marginals $\alpha_1$ and $\alpha_2$. Indeed, for every Borel set $E\subset X$,
\[
 \Pi(E\times X)=\frac{\alpha_1(E)\alpha_2(X)}{m}=\alpha_1(E),
 \qquad
 \Pi(X\times E)=\frac{\alpha_1(X)\alpha_2(E)}{m}=\alpha_2(E).
\]
Set $A=B_{2t}(x,K)$ and $B=B_{2t}(y,K)$ where $K$ is the constant given by Lemma \ref{lem:overlap} with $\varepsilon=\frac{1}{10}$. We have
\[
 \begin{aligned}
 \Pi(A^c\times X)&=\alpha_1(A^c)\le\pi_t^x(A^c)\le\tfrac1{10},\\
 \Pi(X\times B^c)&=\alpha_2(B^c)\le\pi_t^y(B^c)\le\tfrac1{10}.
 \end{aligned}
\]
Since $(A\times B)^c=(A^c\times X)\cup(X\times B^c)$ and $m\ge1/2$ (this follows from $D_t(x,y)\ge \frac{1}{2}$), we obtain
\[
 \Pi(A\times B)\ge m-\Pi(A^c\times X)-\Pi(X\times B^c)
 \ge m-\tfrac15\ge\tfrac3{10}.
\]
As $d_s(x,y)\le L$ and $s\le 2t\le1$, Lemma \ref{lem:overlap}, part (3) gives $d_{2t}(x,y)\le C(L)$. Hence every $(p,q)\in A\times B$ satisfies
\[
 d_{2t}(p,q)\le d_{2t}(p,x)+d_{2t}(x,y)+d_{2t}(y,q)
 \le C(L)+2K=:L'.
\]
Let $0\le f\le1$ and set $w=(f+G_{2t}f)/2$. For $(p,q)\in A\times B$, the definition of $D_{2t}$ and Lemma \ref{lem:overlap} part (1) gives:
\[
 |G_{2t}f(p)-G_{2t}f(q)|\le D_{2t}(p,q)\le1-\delta(L').
\]
Since $|f(p)-f(q)|\le1$, the triangle inequality yields
\[
 \begin{aligned}
 |w(p)-w(q)|
 &\le \tfrac12|f(p)-f(q)|+\tfrac12|G_{2t}f(p)-G_{2t}f(q)|\\
 &\le \tfrac12+\tfrac12(1-\delta(L'))=1-\tfrac12\delta(L').
 \end{aligned}
\]
For $(p,q)\notin A\times B$, we use the bound $|w(p)-w(q)|\le1$. Indeed, since $G_{2t}$ preserves positivity and $G_{2t}1=1$, we have $0\le G_{2t}f\le1$ and hence $0\le w\le1$ on $X$.

Taking $s=2t$ in (\ref{eqn:6.11N}) gives
\[
 G_{2t}f=G_t\left(\frac{f+G_{2t}f}{2}\right)=G_tw.
\]
Since $\pi_t^x=m_{x,y}+\alpha_1$ and $\pi_t^y=m_{x,y}+\alpha_2$, the common part $m_{x,y}$ cancels in the difference
\[
 \begin{aligned}
 G_{2t}f(x)-G_{2t}f(y)
 &=\int_X w\,d\pi_t^x-\int_X w\,d\pi_t^y\\
 &=\int_X w\,d\alpha_1-\int_X w\,d\alpha_2.
 \end{aligned}
\]
By Fubini's theorem and the definition of $\Pi$,
\[
 \begin{aligned}
 \int_{X\times X}w(p)\,d\Pi(p,q)
 &=\frac{\alpha_2(X)}{m}\int_X w\,d\alpha_1=\int_X w\,d\alpha_1,\\
 \int_{X\times X}w(q)\,d\Pi(p,q)
 &=\frac{\alpha_1(X)}{m}\int_X w\,d\alpha_2=\int_X w\,d\alpha_2.
 \end{aligned}
\]
Subtracting these identities and applying the two bounds for $|w(p)-w(q)|$ on $A\times B$ and its complement, we obtain
\[
 \begin{aligned}
 |G_{2t}f(x)-G_{2t}f(y)|
 &=\left|\int_{X\times X}(w(p)-w(q))\,d\Pi(p,q)\right|\\
 &\le \int_{A\times B}|w(p)-w(q)|\,d\Pi
      +\int_{(A\times B)^c}|w(p)-w(q)|\,d\Pi\\
 &\le \bigl(1-\tfrac12\delta(L')\bigr)\Pi(A\times B)+\Pi((A\times B)^c)\\
 &=m-\tfrac12\delta(L')\Pi(A\times B)
 \le m-\tfrac3{20}\delta(L').
 \end{aligned}
\]
Here we used $\Pi(X\times X)=m$ and $\Pi(A\times B)\ge3/10$. Taking the supremum over $0\le f\le1$ and recalling that $m=D_t(x,y)$, we conclude that
\[
 D_{2t}(x,y)\le D_r(x,y)-\tfrac3{20}\delta(L').
\]
\end{proof}

Now it only remains to establish Lemma \ref{lem:overlap}. We need the following two technical propositions to proceed:

\begin{proposition}[Oscillation decay]\label{prop:osc}
Given $L\ge1$, there are $R(L)>L$ and $\delta(L)>0$ such that any
smooth real function $v$ on $B_s(x,R(L))$ satisfying
\begin{equation}\label{eq:supersolutions}
 0\le v\le1,\qquad \Delta_g v\le v/s,\qquad
 \Delta_g(1-v)\le(1-v)/s
\end{equation}
one has 
\begin{equation*}
    \osc_{B_s(x,L)}v\le1-\delta(L). 
\end{equation*}
\end{proposition}
We first observe that Proposition \ref{prop:osc} implies Proposition \ref{prop:oscillation}, which is one of the key propositions to the proof of Theorem \ref{thm:elliptic}. Indeed, we just need to consider:
\begin{equation*}
    v=\frac{q-\inf_{B_s(x,R(L))}q}{\osc_{B_s(x,R(L))}q},
\end{equation*}
then one has
\begin{equation*}
    0\le v\le 1,\,\,\Delta_gv=0\le \frac{v}{s},\,\,\Delta_g(1-v)=0\le \frac{1-v}{s}.
\end{equation*}
Proposition \ref{prop:osc} applied to $v$ will imply Proposition \ref{prop:oscillation}.

The other technical proposition we need is:
\begin{proposition}\label{prop:supersolution}
    For each $D_0>1$ there is a $\delta\in (0,1]$, and constants $C_1',\,C_2'>0$, such that for any $p\in X$ there exists a smooth real-valued function $B$ which satisfies:
    \begin{equation*}
        \Delta_{g/s}B\le C_1',\,\,|B-\min\{\delta d_s(p,\cdot),D_0)\}|\le C_2'.
    \end{equation*}
    In the above, $\delta$ depends on $D_0$, the bound $A$ and the background $(X,\omega)$, and $C_1',\,C_2'$ are independent of $D_0$.
\end{proposition}

Now we explain the proof of Lemma \ref{lem:overlap}, using Proposition \ref{prop:osc} and \ref{prop:supersolution}. We will explain the proofs of these two propositions in the next section.
\begin{proof}
    (of Lemma \ref{lem:overlap}, using Proposition \ref{prop:osc} and \ref{prop:supersolution}) First we show that part (1) of Lemma \ref{lem:overlap} follows from the technical proposition \ref{prop:osc}. Moreover, from the monotonicity proved in Lemma \ref{lem:monotone}, we see that it will suffice to show:
    \begin{equation}
        D_t(x,y)\le 1-\delta(L).
    \end{equation}
    Let $0\le f\le 1$, we just need to show that, by definition: $|G_t(f)(x)-G_t(f)(y)|\le 1-\delta(L)$. Indeed, put $v=G_tf$, then $v$ solves $v-t\Delta_gv=f$. Moreover, since $0\le f\le 1$, we also have $0\le v\le 1$. Therefore, one has $\Delta_gv\le \frac{v}{t}$ and $\Delta_g(1-v)\le \frac{1-v}{t}$. Therefore Proposition \ref{prop:osc} applies and we see that:
    \begin{equation*}
        |v(x)-v(y)|\le \osc_{B_t(x,L)}v\le 1-\delta(L).
    \end{equation*}
    This proves $D_s(x,y)\le 1-\delta(L).$

    For part (2), let $D_0>1$ be a constant to be determined. Let $\delta_0>0$ be the constant given by Proposition \ref{prop:supersolution} with this choice of $D_0$ and the function $B$ is the function given by Proposition \ref{prop:supersolution} when we choose $p=x$. We first note the identity:
    \begin{equation}\label{eqn:6.17N}
        G_t(B+C_2')=B+C_2'+tG_t(\Delta_gB)\le B+C_2'+t\cdot \frac{C_1'}{s}.
    \end{equation}
    Evaluating (\ref{eqn:6.17N}) at $x$, we see that:
    \begin{equation}\label{eqn:6.18N}
        \int_{X}(B+C_2')d\pi_t^x\le B(x)+C_2'+\frac{t}{s}C_1'\le 2C_2'+C_1'.
    \end{equation}
    Moreover, we observe that on $E:=X-B_s(x,\frac{D_0}{\delta_0})$, one has $D_0 \le \delta_0 d_s(x,y),\,\,y\in E$. Therefore, one has $B(y)\ge D_0-C_2',\,\,y\in E.$ Moreover, $B+C_2'\ge 0$ on $X$. Therefore \ref{eqn:6.18N} gives 
    \begin{equation}
        \pi_t^x(X-B_s(x,\frac{D_0}{\delta_0}))\le \frac{2C_2'+C_1'}{D_0}.
    \end{equation}
    Now for given $\varepsilon>0$, we just need to choose $D_0>0$ sufficiently large, so that $\frac{2C_2'+C_1'}{D_0}<\varepsilon$, which is possible since the two constants $C_1',\,C_2'$ can be chosen independent of $D_0$. This proves part (2) of Lemma \ref{lem:overlap}.

    Finally we prove part (3), that $d_s(x,y)\le C(L)$. We choose $R$ sufficiently large so that from part (2), one has:
    \begin{equation}
        \pi_s^x(B_s(x,R))\ge 1-\frac{1}{4}\delta(L),\,\pi_s^y(B_s(y,R))\ge 1-\frac{1}{4}\delta(L)
    \end{equation}
    If $B_s(x,R)\cap B_s(y,R)\neq \emptyset$, then one can immediately conclude that $d_s(x,y)\le 2R$ and one could choose $C(L)=2R$. If this intersection is empty, then $\pi_s^y(B_s(x,R))\le \frac{1}{4}\delta(L)$.

    On the other hand, choosing $f=\chi_{B_s(x,R)}$ in the definition of $D_s$ one has:
    \begin{equation*}
        D_s(x,y)\ge \pi_s^x(B_s(x,R))-\pi_s^y(B_s(x,R))\ge 1-\frac{1}{4}\delta(L)-\frac{1}{4}\delta(L)=1-\frac{1}{2}\delta(L).
    \end{equation*}
    This contradicts part (1).
\end{proof}

\section{the two technical propositions}
The goal of this section will be to explain the proofs of Proposition \ref{prop:osc} and \ref{prop:supersolution}.

\subsection{regularization of a Lipschitz function}
The goal of this subsection is to prove Proposition \ref{prop:supersolution}. We wish to deduce it from the following general fact regarding the normalization of Lipschitz functions where there is a lower Ricci bound. More precisely we have:
\begin{proposition}\label{prop:barrier}
Let $(X,\omega_0)$ be a compact K\"ahler manifold of dimension $n$ with $\Ric_{\omega_0}\ge-2\omega_0$. Given $A'>0$, there exist $\delta_0>0$ and $C$ depending only on $A',n$ with the following property. For any smooth real $h$ with $|h|\le A'$ and $|\partial h|_{\omega_0}\le\delta\le\delta_0$, there is a smooth real $b$ such that
\begin{equation}\label{eq:barrier}
 dd^c b\le8\omega_0,\qquad \|b-h\|_{L^{\infty}(\omega_0)}\le C\delta.
\end{equation}
\end{proposition}

We first explain how to obtain Proposition \ref{prop:supersolution} from Proposition \ref{prop:barrier}.
\begin{proof}
    (of Proposition \ref{prop:supersolution}, using Proposition \ref{prop:barrier}) We are going to apply Proposition \ref{prop:barrier} with the following choices: $\omega_0=a\omega_s$ for an appropriate constant $a>0$, $h=\min\{\delta d_s(p,\cdot),D_0\}$.

    First we note that $Ric(a\omega_s)=Ric(\omega_s)\ge -C_2\omega_s=-\frac{C_2}{a}\cdot a\omega_s$. Therefore we could fix the choice $a=\max(1,\frac{C_2}{2})$ so as to guarantee $Ric(\omega_0)\ge -2\omega_0$. Moreover, we also have $|\min\{\delta d_s(p,\cdot),D_0\}|\le D_0$, so the constant $A'$ in Proposition \ref{prop:barrier} should be taken as $D_0$. In addition, $h$ is Lipschitz with respect to the metric $\omega_s$ with Lipschitz constant $\delta$, therefore $h$ is Lipschitz with constant $\frac{\delta}{\sqrt{a}}\le \delta$ under the metric $a\omega_s$. 

    Therefore, we may apply Proposition \ref{prop:barrier} to get a function $b$ such that $dd^cb\le 8a\omega_s$ and $\|b-\min\{\delta d_s(p,\cdot),D_0\}\|\le 1$. Here we assumed that $\delta$ is chosen small enough so that $\delta\le \delta_0$ and $C\delta\le 1$, where $\delta_0,\,C$ are the constants given by Proposition \ref{prop:barrier} corresponding to $A'=D_0$. Moreover,
    \begin{equation*}
        \Delta_{g/s}b\le 8a tr_{g/s}\omega_s=8atr_{g/s}(g/s+dd^c\psi_s)=8an+8a\Delta_{g/s}\psi_s.
    \end{equation*}
    Therefore, we could take $B=b-8a\psi_s$ to be the function required by Proposition \ref{prop:supersolution}. The only technical question we have is that Proposition \ref{prop:barrier} requires $h$ to be smooth where our choice is not. However, this would be easy to fix. Indeed, by \cite[Theorem~1]{AFLR} we can smooth the truncated distance with uniform error at most $1/2$ and Lipschitz constant at most $2\delta$ in $\omega_s$.
\end{proof}

Before we proceed, we observe that similar argument as above allows us to show that similar conclusions as Proposition \ref{prop:supersolution} also holds for $\omega_t,\,\frac{1}{2}\le t/s \le 2$. This result will be needed in the next subsection. That is:
\begin{lemma}\label{lem:supersolution}
    Let $s,\,t\in (0,1]$ with $\frac{1}{2}\le \frac{t}{s}\le 2$. For any $D_0>1$, there is a $\delta\in (0,1]$ and constants $C_1',\,C_2'>0$ such that for any $p\in X$ there is a smooth real-valued function $B$ which satisfies:
    \begin{equation*}\Delta_{\omega_t}B\le C_1',\,\,|B-\min\{\delta d_s(p,\cdot),D_0\}|\le C_2'.
    \end{equation*}
    In the above, $\delta$ depends on $D_0$, the bound $A$ in Theorem \ref{thm:elliptic}, and the background $(X,\omega)$, and $C_1',\,C_2'$ are independent of $D_0$.
\end{lemma}
\begin{proof}
    We still make exactly the same choice $\omega_0=a\omega_s$ as in the proof of Proposition \ref{prop:supersolution}. Now we have:
    \begin{equation*}
        \Delta_{\omega_t}b\le 8a tr_{\omega_t}\omega_s=8atr_{\omega_t}\big(\frac{t}{s}\omega_t+dd^c(\psi_s-\frac{t}{s}\psi_t)\le 16an+8a\Delta_{\omega_t}(\psi_s-\frac{t}{s}\psi_t).
    \end{equation*}
    Therefore, we could choose $B=b-8a(\psi_s-\frac{t}{s}\psi_t).$
\end{proof}

Now we can focus on the proof of Proposition \ref{prop:barrier}. The most difficult part of the proof is to secure an upper bound for $dd^c$ of the regularized function $b$. We are going to achieve this by considering a family of auxiliary Monge-Amp\`ere equations. More precisely, we are going to consider $v=v_{\lambda},\,\lambda\in [0,1]$ which solves:
\begin{equation}\label{eqn:7.2N}
    \omega_{\lambda}=\omega_0+\frac{1}{8}dd^cv_{\lambda},\,\,\,\log\frac{\omega_{\lambda}^n}{\omega_0^n}=v_{\lambda}+\lambda h.
\end{equation}

Note that $v_0=0$ (by the uniqueness of solution). Therefore (\ref{eqn:7.2N}) gives a continuous deformation from the metric $\omega_0$. Also from maximum principle, we can observe that:
\begin{equation}\label{eqn:Linfinity}
    \|v_{\lambda}\|_{L^{\infty}}\le \|h\|_{L^{\infty}}\le A'.
\end{equation}
The plan is to take $b=-v_1$. It is clear that we have $dd^cb\le 8\omega_0$. The remaining difficult part is:
\begin{lemma}\label{lem:7.3New}
Let $h$ be as assumed in Proposition \ref{prop:barrier} with $\delta_0>0$ small enough.
    Let $v_1$ be the solution to (\ref{eqn:7.2N}) with $\lambda=1$. Then one has $\|v_1+h\|_{L^{\infty}}\le C'\||\partial h|_{\omega_0}\|_{L^{\infty}}.$ Here $C'$ depends only on the bound $A'$ and $n$.
\end{lemma}
Throughout the rest of this section, let $\delta>0$ be a constant such that $\||\partial h|_{\omega_0}\|_{L^{\infty}}\le \delta$. A natural idea to prove Lemma \ref{lem:7.3New} will be to try to estimate $\frac{d}{d\lambda}v_{\lambda}$. Through differentiation of (\ref{eqn:7.2N}), we see that:
\begin{equation}\label{eqn:7.3New}
    (I-\frac{1}{8}\Delta_{\omega_{\lambda}})v'=-h.
\end{equation}
It would be sufficient if we can get a bound for $\|v'\|_{L^{\infty}}$, but the difficulty of doing so is that there is no control on the second derivatives of $h$.

Instead, we consider the following drifted equation. For each $\lambda\in [0,1]$, we denote $U=U_{\lambda}$ to be the solution of 
\begin{equation}\label{eqn:drifted}
    L_{\lambda}U+\frac{\lambda}{16}\omega_{\lambda}^{i\bar{j}}h_iU_{\bar{j}}=h,\,\,L_{\lambda}=I-\frac{1}{8}\Delta_{\omega_{\lambda}}.
\end{equation}
We first need to make sure that (\ref{eqn:drifted}) has a solution:
\begin{lemma}\label{lem:solvabilityDrifted}
For each $\lambda\in [0,1]$ there exists a unique solution $U$ to (\ref{eqn:drifted}) in $C^{\infty}(X,\mathbb{C})$, which depends smoothly on $\lambda.$
\end{lemma}
\begin{proof}
For smooth complex-valued functions $U$ and $\psi$, integration by parts gives
\[
 \begin{aligned}
 &\int_X\bar\psi\big(LU+\tfrac{\lambda}{16}\,\omega_\lambda^{i\bar j}h_iU_{\bar j}\big)
    e^{-\lambda h/2}\omega_\lambda^n\\
 &\qquad=\int_X\big(\bar\psi U+
    \tfrac18\omega_\lambda^{i\bar j}U_{\bar j}\overline{\psi_{\bar i}}\big)
    e^{-\lambda h/2}\omega_\lambda^n .
 \end{aligned}
\]
Since $\partial_i e^{-\lambda h/2}=-\tfrac{\lambda}{2}h_i e^{-\lambda h/2}$, the term from differentiating the weight cancels the drift. Thus the operator in \eqref{eqn:drifted} is formally self-adjoint with respect to $e^{-\lambda h/2}\omega_\lambda^n$. If $U$ lies in its kernel, taking $\psi=U$ gives
\[
 \int_X\bigl(|U|^2+\tfrac18|\bar\partial U|_{\omega_\lambda}^2\bigr)e^{-\lambda h/2}\omega_\lambda^n=0,
\]
so $U=0$. By the Fredholm alternative and elliptic regularity, the operator is an isomorphism from $H^{k+2}(X,\mathbb C)$ to $H^k(X,\mathbb C)$ for every integer $k\ge0$. With the Sobolev norms defined by $\omega_0$, the operator and hence its inverse depend smoothly on $\lambda$. Applying the inverse to $h$ and using Sobolev embedding proves the assertion.
\end{proof}
The plan to prove Lemma \ref{lem:7.3New} will be going through the following lemmas. Before that, we first prove some basic properties about the linearized elliptic operator $L_{\lambda}$, which we denote by $L$ temporarily. We have:
\begin{lemma}\label{lem:basics}
\begin{enumerate}
    \item For any smooth function $f$ on $X$, there is a unique solution $u$ such that $L_{\lambda}u=f$, for any $\lambda\in [0,1]$. Therefore we can denote $u=L_{\lambda}^{-1}f$.
    \item If $L_{\lambda}u\ge 0$ then $u\ge 0$. Therefore, $L_{\lambda}^{-1}$ is a positive linear functional, hence can be extended to be defined for continuous functions on $X$. Moreover, $L^{-1}(1)=1$. Therefore, if $C_1\le f\le C_2$, then $C_1\le L^{-1}(f)\le C_2$.
    \item For $f,\,g\in C^0(X,\mathbb{C})$ we have $|L^{-1}(f\bar{g})|^2\le L^{-1}(|f|^2)L^{-1}(|g|^2).$ In particular, $|L^{-1}f|^2\le L^{-1}(|f|^2).$
    \item For positive $f,\,g\in C^2(X)$, we have
\[
 \begin{aligned}
 L\sqrt{fg}
 &=\frac12\sqrt{\frac{g}{f}}\,Lf+\frac12\sqrt{\frac{f}{g}}\,Lg
   +\frac{\sqrt{fg}}{32}
     \left|\partial\log\frac{f}{g}\right|_{\omega}^2\\
 &\ge\frac12\sqrt{\frac{g}{f}}\,Lf+\frac12\sqrt{\frac{f}{g}}\,Lg .
 \end{aligned}
\]
\item $0\le L^{-1}(\tr_{\omega_{\lambda}}\omega_0)\le n+2A'$.
\end{enumerate}
\end{lemma}
\begin{proof}
    Part (1) follows from elliptic theory and part (2) from the maximum principle. We now prove (3) and (4).

    For (3), fix $x\in X$. Multiplying $g$ by a constant of modulus one, we may assume that $L^{-1}(f\overline g)(x)$ is real and nonnegative. For every $t\in\mathbb R$, positivity gives
\[
 \begin{aligned}
 0&\le L^{-1}(|f-tg|^2)(x)\\
  &=L^{-1}(|f|^2)(x)-2t\bigl|L^{-1}(f\overline g)(x)\bigr|
    +t^2L^{-1}(|g|^2)(x).
 \end{aligned}
\]
If $L^{-1}(|g|^2)(x)>0$, the discriminant is nonpositive. Otherwise, the linear coefficient must vanish. In either case, we obtain the first inequality. Taking $g=1$ gives the second assertion.

For (4) the chain rule gives
\[
 \frac{\Delta_{\omega}f}{f}
 =\Delta_{\omega}\log f+|\partial\log f|_{\omega}^2 .
\]
Applying this identity to $\sqrt{fg}$ and using $\log\sqrt{fg}=\tfrac12(\log f+\log g)$, we obtain
\[
 \begin{aligned}
 \frac{\Delta_{\omega}\sqrt{fg}}{\sqrt{fg}}
 &=\frac12\Delta_{\omega}\log f+\frac12\Delta_{\omega}\log g
   +\frac14|\partial\log f+\partial\log g|_{\omega}^2\\
 &=\frac{\Delta_{\omega}f}{2f}+\frac{\Delta_{\omega}g}{2g}
   -\frac14\left|\partial\log\frac{f}{g}\right|_{\omega}^2 .
 \end{aligned}
\]
Multiplying by $-\sqrt{fg}/8$ and adding $\sqrt{fg}=\tfrac12\sqrt{g/f}\,f+\tfrac12\sqrt{f/g}\,g$ gives the identity for $L=1-\tfrac18\Delta_{\omega}$. The inequality follows by dropping the nonnegative last term.

For (5), $L^{-1}(\tr_{\omega_{\lambda}}\omega_0)\ge 0$ since $\tr_{\omega_{\lambda}}\omega_0\ge 0$ by (2). For the other inequality, we note the identity $n=tr_{\omega_{\lambda}}\omega_0+v-Lv$. This gives $L^{-1}(\tr_{\omega_{\lambda}}\omega_0)=n-L^{-1}v+v\le n+2A'$. Here we used that $\|v\|_{L^{\infty}}\le A'$ by (\ref{eqn:Linfinity}) and $\|L^{-1}v\|_{L^{\infty}}\le A'$ by positivity.
\end{proof}

Denote $\tilde{h}(\lambda)=L_{\lambda}^{-1}h$. We have:

\begin{lemma}\label{lem:drift-comparison}
Let $U=U_\lambda$ solve \eqref{eqn:drifted}. If $\delta_0$ is sufficiently small, then for all $\lambda\in[0,1]$,
\[
 \|U_{\lambda}-\widetilde{h}(\lambda)\|_{L^{\infty}}\le C\delta^2 .
\]
Both $C$ and the smallness threshold for $\delta_0$ depend only on $A'$ and $n$.
\end{lemma}
When we consider the family $U_{\lambda}$ instead, it would be much easier to estimate the variation with respect to $\lambda$.
\begin{lemma}[Variation of $U_\lambda$]\label{lem:variation-U}
For $\delta_0$ sufficiently small and every $\lambda\in[0,1]$, we have the pointwise bound $|U_{\lambda}'|\le C\delta\sqrt{1+\widetilde{h}'(\lambda)}$ and hence
\[
 \|U_\lambda-U_0\|_{L^{\infty}}\le C\delta .
\]
Both $C$ and the smallness threshold for $\delta_0$ depend only on $A'$ and $n$. $U_{\lambda}'$ and $\tilde{h}'(\lambda)$ denote the derivatives with respect to $\lambda$.
\end{lemma}
In the course of the proof, we are going to show that one always have $\tilde{h}'(\lambda)\ge 0$. To see how the estimate for $\|U_{\lambda}-U_0\|_{L^{\infty}}$, we note that:
\begin{equation*}
\begin{split}
    &|U_{\lambda}-U_0|=|\int_0^{\lambda}U_{\mu}'d\mu|\le C\delta \int_0^{\lambda}\sqrt{1+\tilde{h}'(\mu)}d\mu\le C\delta\big(\int_0^1(1+\tilde{h}'(\mu))d\mu\big)^{\frac{1}{2}}\\
    &\le C\delta(1+\|\tilde{h}(0)\|_{L^{\infty}}+\|\tilde{h}(1)\|_{L^{\infty}})^{\frac{1}{2}}.
    \end{split}
\end{equation*}
On the other hand, since $\tilde{h}(\lambda)-\frac{1}{8}\Delta_{\omega_{\lambda}}\tilde{h}(\lambda)=h$, we see from maximum principle that $|\tilde{h}(\lambda)|\le \|h\|_{L^{\infty}}\le A',\,\lambda\in [0,1]$. This gives $\|U_{\lambda}-U_0\|_{L^{\infty}}\le C\sqrt{1+2A'}\delta$.

One final piece for the proof of Lemma \ref{lem:7.3New} is that:
\begin{lemma}\label{lem:initial-U}
We have
\[
 \|U_0-h\|_{L^{\infty}}\le C_n'\delta .
\]
\end{lemma}
Now we explain how to use Lemma \ref{lem:drift-comparison}, \ref{lem:variation-U} and \ref{lem:initial-U} to deduce Lemma \ref{lem:7.3New}. Indeed, they combined woud give that for $\delta_0$ chosen small enough, one has:
\begin{equation}\label{eqn:7.5New}
    \|\tilde{h}(\lambda)-h\|_{L^{\infty}}\le \|\tilde{h}(\lambda)-U_{\lambda}\|_{L^{\infty}}+\|U_{\lambda}-U_0\|_{L^{\infty}}+\|U_0-h\|_{L^{\infty}}\le C\delta.
\end{equation}
From (\ref{eqn:7.3New}), we see that $v'=-\tilde{h}(\lambda)$. Therefore:
\begin{equation*}
    v_1+h=\int_0^1v'(\lambda)d\lambda+h=\int_0^1(h-\tilde{h}(\lambda))d\lambda.
\end{equation*}
So (\ref{eqn:7.5New}) gives the result.

Now it only remains to establish Lemmas \ref{lem:drift-comparison}, \ref{lem:variation-U} and \ref{lem:initial-U} to deduce Lemma \ref{lem:7.3New}. We start with Lemma \ref{lem:initial-U}:
\begin{proof}
    At $\lambda=0$ we have $v_0=0$, so $\omega_\lambda |_{\lambda = 0}=\omega_0$, $L=1-\tfrac18\Delta_{\omega_0}$ and $U_0=L^{-1}h$.

Fix $x\in X$. Since $\Ric_{\omega_0}\ge-2\omega_0$, Laplacian comparison gives $\Delta_{\omega_0}\sqrt{1+d_{\omega_0}(x,\cdot)^2}\le C_n$ in the weak sense. Hence
\[
 L\left(\sqrt{1+d_{\omega_0}(x,\cdot)^2}+\frac{C_n}{8}\right)
 \ge \sqrt{1+d_{\omega_0}(x,\cdot)^2}
 \ge d_{\omega_0}(x,\cdot).
\]
By the weak maximum principle,
\[
 L^{-1}\bigl(d_{\omega_0}(x,\cdot)\bigr)
 \le \sqrt{1+d_{\omega_0}(x,\cdot)^2}+\frac{C_n}{8}.
\]
Evaluating at $x$ and using $d_{\omega_0}(x,x)=0$, we obtain
\[
 \left[L^{-1}\bigl(d_{\omega_0}(x,\cdot)\bigr)\right](x)
 \le 1+\frac{C_n}{8}.
\]
Since $L^{-1}$ preserves constants and order, the Lipschitz bound $|h(y)-h(x)|\le C\delta\,d_{\omega_0}(x,y)$ gives
\[
 \begin{aligned}
 |U_0(x)-h(x)|
 &=\left|\left[L^{-1}\bigl(h-h(x)\bigr)\right](x)\right|\\
 &\le C\delta\left[L^{-1}\bigl(d_{\omega_0}(x,\cdot)\bigr)\right](x)
 \le C_n'\delta .
 \end{aligned}
\]
Taking the supremum over $x$ yields $\|U_0-h\|_{L^{\infty}(\omega_0)}\le C_n'\delta$.
\end{proof}

In order to prove Lemma \ref{lem:drift-comparison} and Lemma \ref{lem:variation-U}, one needs the following estimates for each $U_{\lambda}$. These estimates made crucial use of the drift term in (\ref{eqn:drifted}).

\begin{lemma}\label{lem:drift}
Let $U=U_\lambda$ solve \eqref{eqn:drifted}.
If $\delta_0$ is sufficiently small, then for all $\lambda\in[0,1]$,
\begin{equation}\label{eq:drift-bound}
 \||\bar\partial U|_{\omega_{\lambda}}\|_{L^{\infty}}^2+
 \tfrac18\big\|L_{\lambda}^{-1}\big(|dd^c U|_{\omega_\lambda}^2\big)\big\|_{L^{\infty}}
 \le C\delta^2 .
\end{equation}
Here $C$ depends only on the bound $A'$ and $n$.
\end{lemma}

We first explain how to use Lemma \ref{lem:drift} to prove Lemma \ref{lem:drift-comparison} and Lemma \ref{lem:variation-U}, before presenting the proof of Lemma \ref{lem:drift}.
\begin{proof}
    (Of Lemma \ref{lem:drift-comparison}, using Lemma \ref{lem:drift})
Subtract $L\widetilde{h}=h$ from \eqref{eqn:drifted} and apply $L^{-1}$. By Lemma~\ref{lem:basics}, part (3) with $f=\omega_{\lambda}^{i\bar j}h_iU_{\bar j}$ and $g=1$, we obtain
\[
 \begin{aligned}
 |U_{\lambda}-\widetilde{h}(\lambda)|
 &=\tfrac{\lambda}{16}\big|L^{-1}(\omega_{\lambda}^{i\bar j}h_i(U_{\lambda})_{\bar j})\big|\\
 &\le \tfrac{\lambda}{16}
 \bigl(L^{-1}(|\omega_{\lambda}^{i\bar j}h_i(U_{\lambda})_{\bar j}|^2)\bigr)^{1/2}\\
 &\le \tfrac{\lambda}{16}\delta\||\bar\partial U_{\lambda}|_{\omega_{\lambda}}\|_{L^{\infty}}
 \bigl(L^{-1}(\tr_{\omega_{\lambda}}\omega_0)\bigr)^{1/2}\le C\delta^2 .
 \end{aligned}
\]
The last inequality follows from Lemma \ref{lem:basics}, part (5) and the bound
$\||\bar\partial U_{\lambda}|_{\omega_{\lambda}}\|_{L^{\infty}}^2\le C\delta^2$
in Lemma~\ref{lem:drift}.
\end{proof}

Now we prove Lemma \ref{lem:variation-U}, using Lemma \ref{lem:drift}. First we make the following preliminary observation:
\begin{lemma}[Differentiation of the Monge-Amp\'ere equation]\label{lem:variation-identities}
For every $\lambda\in[0,1]$,
\[
 v'=-\widetilde{h},\qquad
 \omega_{\lambda}'=-\tfrac18 dd^c\widetilde{h},\qquad
 \widetilde{h}'(\lambda)=-v''=\tfrac1{64}L_{\lambda}^{-1}\big(|dd^c \widetilde{h}|_{\omega_{\lambda}}^2\big)\ge0.
\]
In the above, $'$ and $''$ means differentiation with respect to $\lambda$.
\end{lemma}

\begin{proof}
Differentiating \eqref{eqn:7.2N} gives
\[
 v'+h=\tr_{\omega_{\lambda}}\omega_{\lambda}'=\tfrac18\Delta_{\omega_{\lambda}}v'.
\]
Thus $v'=-L^{-1}h=-\widetilde{h}$ and $\omega_{\lambda}'=-\tfrac18 dd^c \widetilde{h}$. Differentiating \eqref{eqn:7.2N} a second time and using the matrix identity
\[
 \frac{d^2}{d\lambda^2}\log\det A
 =\operatorname{tr}(A^{-1}A'')
 -\operatorname{tr}(A^{-1}A'A^{-1}A'),
\]
we obtain
\[
 v''=\tr_{\omega_{\lambda}}\omega_{\lambda}''-|\omega_{\lambda}'|_{\omega_{\lambda}}^2.
\]
Since $\omega_{\lambda}''=\tfrac18 dd^c v''$ and $\omega_{\lambda}'=-\tfrac18 dd^c \widetilde{h}$,
\[
 v''=\tfrac18\Delta_{\omega_{\lambda}}v''-\tfrac1{64}|dd^c \widetilde{h}|_{\omega_{\lambda}}^2.
\]
The last identity follows by applying $L^{-1}$ and using $v''=-\widetilde{h}'$. The inequality follows from the positivity of $L^{-1}$.
\end{proof}
Now we present the proof of Lemma \ref{lem:variation-U}.
\begin{proof}
    (of Lemma \ref{lem:variation-U}, using Lemma \ref{lem:drift})
   
\textbf{Step 1.} \emph{The differentiated drift equation.}
Since $h$ is independent of $\lambda$, differentiating \eqref{eqn:drifted} gives
\[
 LU'+\tfrac{\lambda}{16}\,\omega_\lambda^{i\bar j}h_i(U')_{\bar j}=\mathcal F,
\]
where
\[
 \mathcal F=\tfrac18(\omega_{\lambda}^{i\bar j})'U_{i\bar j}
 -\tfrac{\lambda}{16}(\omega_{\lambda}^{i\bar j})'h_iU_{\bar j}
 -\tfrac1{16}\omega_{\lambda}^{i\bar j}h_iU_{\bar j}.
\]
The last term comes from differentiating the coefficient $\lambda/16$ in \eqref{eqn:drifted} and moving the resulting term to the right-hand side. Here and in the following, we may suppress writing $\lambda$ in quantities $U$ and $\tilde{h}$, as well as in the operator $L_{\lambda}$ when there is no confusion. By Lemma~\ref{lem:variation-identities}, $(\omega_{\lambda}^{-1})'=\tfrac18\omega_{\lambda}^{-1}(dd^c\widetilde{h})\omega_{\lambda}^{-1}$. Together with the gradient bound in Lemma~\ref{lem:drift}, this gives
\[
 |\mathcal F|\le
 \tfrac1{64}|dd^c \widetilde{h}|_{\omega_{\lambda}}\big(|dd^c U|_{\omega_{\lambda}}+C\delta^2\sqrt{\tr_{\omega_{\lambda}}\omega_0}\big)
 +C\delta^2\sqrt{\tr_{\omega_{\lambda}}\omega_0} .
\]
We wish to estimate $L^{-1}(|\mathcal{F}|)$. Since $L^{-1}(|dd^c \widetilde{h}|_{\omega_{\lambda}}^2)=64\widetilde{h}'$, Lemma~\ref{lem:basics} part (3) and Lemma \ref{lem:drift} give
\[
 \tfrac1{64}L^{-1}\big(|dd^c \widetilde{h}|_{\omega_{\lambda}}\,|dd^c U|_{\omega_{\lambda}}\big)
 \le \tfrac18\sqrt{\widetilde{h}'}\,\big(L^{-1}(|dd^c U|_{\omega_{\lambda}}^2)\big)^{1/2}
 \le C\delta\sqrt{\widetilde{h}'} .
\]
For the mixed term, Lemma~\ref{lem:basics} part (3) and part (5) give
\[
 L^{-1}\bigl(|dd^c\widetilde{h}|_{\omega_{\lambda}}
              \sqrt{\tr_{\omega_\lambda}\omega_0}\bigr)
 \le 8\sqrt{\widetilde{h}'}\,
       \bigl(L^{-1}(\tr_{\omega_\lambda}\omega_0)\bigr)^{1/2}
 \le C\sqrt{\widetilde{h}'} .
\]
Taking $f=\sqrt{\tr_{\omega_{\lambda}}\omega_0}$ and $g=1$ in Lemma~\ref{lem:basics} part (3), we also obtain
\[
 L^{-1}\bigl(\sqrt{\tr_{\omega_{\lambda}}\omega_0}\bigr)
 \le \bigl(L^{-1}(\tr_{\omega_{\lambda}}\omega_0)\bigr)^{1/2}
 \le \sqrt{n+2A}.
\]
Combining these three estimates, we obtain
\begin{equation}\label{eq:source}
 L^{-1}(|\mathcal F|)\le C\delta\sqrt{1+\widetilde{h}'} .
\end{equation}

\smallskip
\noindent\textbf{Step 2.} \emph{The weighted trace estimate.}
By Lemma~\ref{lem:variation-identities},
\[
 \begin{aligned}
 L(1+\widetilde{h}')&=1+\tfrac1{64}|dd^c\widetilde{h}|_{\omega_{\lambda}}^2,\\
 L\bigl(1+L^{-1}(\tr_{\omega_{\lambda}}\omega_0)\bigr)
 &=1+\tr_{\omega_{\lambda}}\omega_0 .
 \end{aligned}
\]
Both arguments are positive since $\widetilde{h}'\ge0$ and $L^{-1}$ preserves nonnegativity. Lemma~\ref{lem:basics} part (4) gives
\[
 \begin{aligned}
 &L\sqrt{(1+\widetilde{h}')\bigl(1+L^{-1}(\tr_{\omega_{\lambda}}\omega_0)\bigr)}\\
 &\quad\ge \frac12
 \sqrt{\frac{1+L^{-1}(\tr_{\omega_{\lambda}}\omega_0)}{1+\widetilde{h}'}}\,
 L(1+\widetilde{h}')\\
 &\qquad\quad+\frac12
 \sqrt{\frac{1+\widetilde{h}'}{1+L^{-1}(\tr_{\omega_{\lambda}}\omega_0)}}\,
 (1+\tr_{\omega_{\lambda}}\omega_0)\\
 &\quad\ge \frac{\sqrt{1+\widetilde{h}'}}{2\sqrt{1+n+2A}}\,
 (1+\tr_{\omega_{\lambda}}\omega_0).
 \end{aligned}
\]
In the last step we discarded the nonnegative first term and used Lemma \ref{lem:basics} part (5). Applying $L^{-1}$ and using $1+L^{-1}(\tr_{\omega_\lambda}\omega_0)\le 1+n+2A'$ once more gives
\begin{equation}\label{eq:weighted}
 L^{-1}\bigl(\sqrt{1+\widetilde{h}'}\,\tr_{\omega_\lambda}\omega_0\bigr)
 \le C\sqrt{1+\widetilde{h}'}.
\end{equation}

\smallskip
\noindent\textbf{Step 3.} \emph{The quotient estimate.}
Taking $f=1+\widetilde{h}'$ and $g=1$ in Lemma~\ref{lem:basics} part (4) and using $L1=1$, we obtain
\[
 L\sqrt{1+\widetilde{h}'}
 =\frac{\sqrt{1+\widetilde{h}'}}{2}
 +\frac{L(1+\widetilde{h}')}{2\sqrt{1+\widetilde{h}'}}
 +\frac{|\partial\sqrt{1+\widetilde{h}'}|_{\omega_\lambda}^2}
       {8\sqrt{1+\widetilde{h}'}} .
\]
Denote $H=\sqrt{1+\tilde{h}'}$, 
the quotient rule gives
\[
 \begin{aligned}
 L\left(\frac{|U'|^2}{H}\right)
 &=\frac{2\Re(\overline{U'}\,LU')}{H}
   -\frac{|U'|^2}{H^2}\,LH-\frac{|\partial U'|_{\omega_\lambda}^2+|\bar\partial U'|_{\omega_\lambda}^2}
             {8H}
   -\frac{|U'|^2|\partial H|_{\omega_{\lambda}}^2}
         {4H^3}+\frac{\Re\langle\partial |U'|^2,\partial H\rangle_{\omega_{\lambda}}}
             {4H^2} .
 \end{aligned}
\]
Since
\begin{equation}\label{eqn:7.10New}
 \bigl|\partial |U'|^2\bigr|_{\omega_\lambda}^2
 \le 2|U'|^2\bigl(|\partial U'|_{\omega_{\lambda}}^2+|\bar\partial U'|_{\omega_{\lambda}}^2\bigr),
\end{equation}
Young's inequality bounds the last term of (\ref{eqn:7.10New}) by
\[
 \frac{|\partial U'|_{\omega_{\lambda}}^2+|\bar\partial U'|_{\omega_{\lambda}}^2}
      {12H}
 +\frac{3|U'|^2|\partial H|_{\omega_{\lambda}}^2}
       {8H^3} .
\]
Substituting the formula for $LH$ and using
$LH\ge \frac{|\partial H|^2}{8H}$ from Lemma~\ref{lem:variation-identities}, we obtain
\[
 L\left(\frac{|U'|^2}{H}\right)
 +\frac{|\partial U'|_{\omega_{\lambda}}^2+|\bar\partial U'|_{\omega_{\lambda}}^2}
       {24H}
 \le \frac{2\Re(\overline{U'}\,LU')}{H} .
\]

\smallskip
\noindent\textbf{Step 4.} \emph{The pointwise bound for $U'$}
The equation for $U'$ in Step~1 and the bound
$|\partial h|_{\omega_{\lambda}}\le\delta\sqrt{\tr_{\omega_{\lambda}}\omega_0}$ give
\[
 \begin{aligned}
 2\Re(\overline{U'}\,LU')
 &\le 2|U'|\,|\mathcal F|
   +\tfrac{\lambda}{8}\delta |U'|\,|\bar\partial U'|_{\omega_\lambda}
      \sqrt{\tr_{\omega_{\lambda}}\omega_0}\\
 &\le 2|U'|\,|\mathcal F|+\tfrac1{48}|\bar\partial U'|_{\omega_{\lambda}}^2
   +C\delta^2|U'|^2\tr_{\omega_{\lambda}}\omega_0 .
 \end{aligned}
\]
We put 
$N=\|U'/H\|_\infty$. Substituting in the inequality of Step~3
and absorbing the gradient term gives
\[
 L\left(\frac{|U'|^2}{H}\right)
 +\frac{|\partial U'|_{\omega_{\lambda}}^2+|\bar\partial U'|_{\omega_{\lambda}}^2}
       {48H}
 \le 2N|\mathcal F|+C\delta^2N^2H\tr_{\omega_{\lambda}}\omega_0 .
\]
Apply $L^{-1}$ and use \eqref{eq:source} and \eqref{eq:weighted}.
Dividing by $H$ and taking the supremum gives
\[
 N^2\le C\delta N+C\delta^2N^2 .
\]
Choosing $\delta_0$ so that $C\delta_0^2\le\tfrac12$ and absorbing the last term gives
\begin{equation}\label{eq:derivative}
 |U'|\le C\delta\sqrt{1+\widetilde{h}'} .
\end{equation}
This finishes the proof of Lemma \ref{lem:variation-U}.
\end{proof}
Now it only remains to establish Lemma \ref{lem:drift}. As one can see from the computations below, the drift term allows us to cancel the second derivative terms of $h$ arising from the estimate. 

\begin{proof}
    (of Lemma \ref{lem:drift})
Let $V^i=\omega_{\lambda}^{i\bar j}U_{\bar j}$. In normal holomorphic coordinates for $\omega_\lambda$, the Bochner formula for $U$ gives
\begin{equation}\label{eq:complex-bochner}
 \begin{aligned}
 \Delta_{\omega_\lambda}|\bar\partial U|_{\omega_\lambda}^2
 &=\Ric_{\omega_\lambda}(V,\bar V)
 +\sum_{i,j}(|U_{i\bar j}|^2+|U_{\bar i\bar j}|^2)\\
 &\quad+2\Re\sum_j(\partial_{\bar j}\Delta_{\omega_{\lambda}}U)
                   \overline{U_{\bar j}} .
 \end{aligned}
\end{equation}
We identify $dd^c U$ with its coefficient matrix $(U_{i\bar j})$, also for complex $U$. The Ricci term comes from differentiating the inverse metric twice. Writing \eqref{eqn:drifted} as
\[
 \Delta_{\omega_{\lambda}}U=8(U-h)+\frac{\lambda}{2}\,
 \omega_{\lambda}^{i\bar j}h_iU_{\bar j}
\]
and differentiating in these coordinates gives
\[
 \partial_{\bar j}\Delta_{\omega_{\lambda}}U
 =8(U_{\bar j}-h_{\bar j})
 +\frac{\lambda}{2}\sum_i\big(h_{i\bar j}U_{\bar i}+h_iU_{\bar i\bar j}\big).
\]
By \eqref{eqn:7.2N}, $\Ric(\omega_{\lambda})=\Ric(\omega_0)-dd^c(v+\lambda h)$. Recall that $\omega_{\lambda}= \omega_0 + \frac{1}{8}dd^c v$ and the assumption that $\Ric(\omega_0)\ge -2 \omega_0$. We can estimate that:
\begin{equation}\label{eq:ric omega lam}
\begin{split}
     \Ric(\omega_{\lambda})&=\Ric(\omega_0)-dd^c v - \lambda dd^c h = \Ric(\omega_0) + 8 \omega_0 - 8 \omega_{\lambda} -\lambda dd^c h \\
    & \ge 6 \omega_0 - 8 \omega_{\lambda} - \lambda dd^c h
\end{split}
\end{equation}In \eqref{eq:complex-bochner}, the Hessian term from differentiating the drift in \eqref{eqn:drifted} cancels the one from the Ricci tensor, since
\[
 2\cdot\frac{\lambda}{2}\Re\sum_{i,j}h_{i\bar j}U_{\bar i}\overline{U_{\bar j}}
 -\lambda dd^c h(V,\bar V)=0.
\]
Since $|\partial h|_{\omega_{\lambda}}\le\delta\sqrt{\tr_{\omega_{\lambda}}\omega_0}$, the contribution of the terms $h_iU_{\bar i\bar j}$ is bounded in absolute value by
\[
 \tfrac12\sum_{i,j}|U_{\bar i\bar j}|^2
 +C\delta^2|\bar\partial U|_{\omega_{\lambda}}^2\tr_{\omega_{\lambda}}\omega_0 .
\]
The term $-8h_{\bar j}$ in $\partial_{\bar j}\Delta_{\omega_{\lambda}}U$ contributes
\[
 -16\Re\sum_j h_{\bar j}\overline{U_{\bar j}}
 =-16\Re\bigl(\partial h(V)\bigr)
\]
to \eqref{eq:complex-bochner}, since $h$ is real and $V^j=U_{\bar j}$ in these coordinates. Its absolute value is bounded by
\[
 16|\partial h|_{\omega_0}|V|_{\omega_0}
 \le 16\delta |V|_{\omega_0}
 \le 4|V|_{\omega_0}^2+16\delta^2 .
\]
Since $\Ric(\omega_0)\ge-2\omega_0$, the Ricci term after cancellation is bounded below by $6|V|_{\omega_0}^2-8|\bar\partial U|_{\omega_\lambda}^2$. This absorbs $4|V|_{\omega_0}^2$. Combining the remaining term with $16|\bar\partial U|_{\omega_\lambda}^2$ from $8U$ and dividing by eight gives
\begin{equation}\label{eq:drift-gradient}
 L\big(|\bar\partial U|_{\omega_{\lambda}}^2\big)+\tfrac18|dd^c U|_{\omega_{\lambda}}^2
 \le C\delta^2+C\delta^2|\bar\partial U|_{\omega_{\lambda}}^2\tr_{\omega_{\lambda}}\omega_0.
\end{equation}

By Lemma~\ref{lem:basics}, parts (2) and (5),
\[
 L^{-1}\big(|\bar\partial U|_{\omega_{\lambda}}^2\tr_{\omega_{\lambda}}\omega_0\big)
 \le\||\bar\partial U|_{\omega_{\lambda}}\|_{L^{\infty}}^2 L^{-1}(\tr_{\omega_{\lambda}}\omega_0)
 \le(n+2A')\||\bar\partial U|_{\omega_{\lambda}}\|_{L^{\infty}}^2 .
\]
Applying $L^{-1}$ to \eqref{eq:drift-gradient} gives
\[
 |\bar\partial U|_{\omega_{\lambda}}^2+\tfrac18 L^{-1}\bigl(|dd^c U|_{\omega_{\lambda}}^2\bigr)
 \le C\delta^2+C\delta^2(n+2A')\||\bar\partial U|_{\omega_{\lambda}}\|_{L^{\infty}}^2 .
\]
Choose $\delta_0$ so that $C\delta_0^2(n+2A')\le\tfrac12$. Since $L^{-1}(|dd^c U|_{\omega_{\lambda}}^2)\ge0$, taking the supremum gives
\[
 \tfrac12\||\bar\partial U|_{\omega_{\lambda}}\|_{L^{\infty}}^2\le C\delta^2 .
\]
Substitution into the preceding pointwise estimate yields $\|L^{-1}(|dd^c U|_{\omega_\lambda}^2)\|_{L^{\infty}(\omega_\lambda)}\le C\delta^2$.
\end{proof}

\subsection{oscillation decay estimate}
The goal of this subsection is to prove Proposition \ref{prop:osc} and we show that it follows from the following sublevel set estimate:
\begin{lemma}\label{lem:sublevel}
    For any $L\ge 1$ and $C_0\ge 0$, there are $R(L)>r(L)>L$ and $C_L>1$ such that for any positive smooth supersolution $v$ satisfying $\Delta_{g/s}v\le C_0v$ on $B_s(x,R(L))$, one has:
    \begin{equation*}
   \mu\big(\{v\le C_Lv(y)\}\cap B_s(x,r(L)))>\frac{3}{4}\mu(B_s(x,r(L))),\text{ for any $y\in B_s(x,L)$}.
        \end{equation*}
        Here $r(L),\,R(L)$ depend only on $L$, the bound $A$, and the background $(X,\omega)$, and $C_L$ may additionally depend on $C_0$.
\end{lemma}
We now explain how to get Proposition \ref{prop:osc} from Lemma \ref{lem:sublevel}. 
\begin{proof}
    (of Proposition \ref{prop:osc}, using Lemma \ref{lem:sublevel}) We are going to apply Lemma \ref{lem:sublevel} to $v+\varepsilon$ and $1-v+\varepsilon$. They both satisfy the assumptions of Lemma \ref{lem:sublevel} with $C_0=1$ since $\Delta_{g/s}=s\Delta_g$. For any $y,\,z\in B_s(x,L)$, Lemma \ref{lem:sublevel} gives:
    \begin{equation}
    \begin{split}
        &\mu(\{v+\varepsilon\le C_L(v+\varepsilon)(y)\}\cap B_s(x,r(L)))>\frac{3}{4}\mu(B_s(x,r(L))),\\
        &\mu(\{1-v+\varepsilon\le C_L(1-v+\varepsilon)(z)\}\cap B_s(x,r(L)))>\frac{3}{4}\mu(B_s(x,r(L))).
        \end{split}
    \end{equation}
    Therefore, there exists $w\in B_s(x,r(L))$ such that:
    \begin{equation*}
        v(w)+\varepsilon\le C_L(v+\varepsilon)(y),\,1-v(w)+\varepsilon\le C_L(1-v+\varepsilon)(z).
    \end{equation*}
    Adding the inequalities and letting $\varepsilon\downarrow0$ gives $v(z)-v(y)\le 1-C_L^{-1}$. Switching $y$ and $z$, we obtain the desired conclusion with $\delta(L)=C_L^{-1}.$
\end{proof}
Now it only remains to establish Lemma \ref{lem:sublevel}, and we make a further reduction of Lemma \ref{lem:sublevel}, and it will suffice to show the following. We denote $d\nu=\frac{(g/s)^n}{V_s(x)}$ where $V_s(x)$ is the volume of $B_s(x,1)$ under the metric $g/s$. 
\begin{lemma}\label{lem:reduction}
For any $L\ge 1$ and $C_0\ge 0$, there exists $c_*>0$, and $r(L)>L$ such that for any positive smooth supersolution $v$ satisfying $\Delta_{g/s}v\le C_0v$ on $B_s(x,r(L))$, one has:
\begin{equation*}
    \nu(\{v\le 4v(y)\}\cap B_s(x,r(L)))\ge c_*,\,\,\text{ for any $y\in B_s(x,L)$.}
\end{equation*}
The radius $r(L)$ depends only on $L$, $A$ and $(X,\omega)$. The constant $c_*$ may also depend on $C_0$.
\end{lemma}
We first explain how the reduction of Lemma \ref{lem:sublevel} to \ref{lem:reduction} works. 
First we wish to show the existence of a ``good" cut-off function. Namely,
\begin{lemma}\label{lem:cut-off}
    For each $r\ge 1$, there exists $R_r>5r$ and a Lipschitz function $0\le \eta\le 1$ with $\eta=1$ on $B_s(x,5r)$, compactly supported on $B_s(x,R_r)$ such that:
    \begin{equation}\label{eqn:7.15N}
        \int_X|\partial \eta|^2_{g/s}d\nu \le C_r.
    \end{equation}
    Here $R_r,\,C_r$ depend only on $r$, the bound $A$ given by Theorem \ref{thm:elliptic}, and the background $(X,\omega).$
\end{lemma}
\begin{proof}
    We need to use Proposition \ref{prop:supersolution} with $p=x$, and $D_0>0$ sufficiently large, say, $D_0=5+2C_2'+3$. Let $\delta>0$ be the constant determined by $D_0$ given by Proposition \ref{prop:supersolution}. We wish to take $\psi=(5+C_2'+1-B)_+$ where $B$ is the function given by Proposition \ref{prop:supersolution}. We wish to take $\eta=\min(1,\psi).$ Now we check that $\eta$ satisfies the assumptions. 

    On $B_s(x,5)$, we have $B\le \delta\cdot 5+C_2'$. Therefore, $\psi\ge 1$ on $B_s(x,5)$ which implies $\eta=1$ on $B_s(x,5)$. On the other hand, $\psi(y)=0$ if $\delta d_s(x,y)\ge D_0$, in which case we would have $B(y)\ge D_0-C_2'$ by Proposition \ref{prop:supersolution}, which implies $\psi=0$ hence also $\eta=0$ outside $B_s(x,\frac{D_0}{\delta})$. We take $R_r=\frac{D_0}{\delta}+1$

    It only remains to check (\ref{eqn:7.15N}), for this we have
    \begin{equation}
        \int_X|\partial \eta|^2_{g/s}d\nu\le \int_X|\partial \psi|^2_{g/s}d\nu=\int_X\psi \Delta_{g/s}Bd\nu\le \int_X C_1'\psi d\nu\le C_1' (5r + 2C_2' +1 )\frac{\mu(B_s(x,R_r)}{\mu(B_s(x,1)}.
    \end{equation}
    The last term is bounded (with a bound depending on $r$) due to Corollary \ref{cor:6.2New}.
\end{proof}
Now we are ready to show how Lemma \ref{lem:reduction} implies Lemma \ref{lem:sublevel}.
\begin{proof}
    (of Lemma \ref{lem:sublevel}, using Lemma \ref{lem:reduction}) Let $v$ be as assumed in Lemma \ref{lem:sublevel}, with the parameters to be chosen below. Set $w=\log v$. Then $\Delta_{g/s}w\le C_0-|\partial w|^2_{g/s}$. Let $\eta$ be the function given by Lemma \ref{lem:cut-off} with $r=r(L)$, we multiply by $\eta^2$ and integrate by parts. We also take $R(L)$ to be $R_r$ given by Lemma \ref{lem:cut-off}. We find that:
    \begin{equation*}
    \begin{split}
        \int_X|\partial w|^2_{g/s}&\eta^2d\nu\le \int_XC_0\eta^2d\nu+\int_X2\eta\langle \partial \eta,\partial w\rangle_{g/s}d\nu\\
        &\le \int_XC_0\eta^2d\nu+\frac{1}{2}\int_X\eta^2|\partial w|^2_{g/s}d\nu+2\int_X|\partial \eta|^2_{g/s}d\nu.
        \end{split}
    \end{equation*}
    Therefore,
    \begin{equation*}
        \int_{B_s(x,5r)}|\partial w|^2_{g/s}d\nu\le C\big(\int_X\eta^2d\nu+\int_X|\partial \eta|^2_{g/s}d\nu\big)\le C.
    \end{equation*}
    Here $C$ depends on $L$, the bound $A$ in Theorem \ref{thm:elliptic} and the background $(X,\omega)$. Note that $\eta$ is supported on $B_s(x,R(L))$, it will suffice to assume $v$ defined on $R(L)$ in order for the above calculations to hold. From Lemma \ref{lem:Poincare-g}, we see that there exists $b\in \mathbb{R}$ such that:
    \begin{equation*}
        \int_E(b-w)d\nu\le \int_{B_s(x,r)}|w-b|d\nu\le C_r\bigg(\int_{B_s(x,5r)}|\partial w|^2_{g/s}d\nu\bigg)^{\frac{1}{2}}\le C_r'.
    \end{equation*}
    Here $E=\{v\le 4v(y)\}\cap B_s(x,r)$. Therefore, we see that $b\le \log(4v(y))+\frac{C_r'}{c_*}$, where $c_*$ is given by Lemma \ref{lem:reduction}. We get that:
    \begin{equation*}
        T\nu(\{w\ge b+T\}\cap B_s(x,r))\le \int_{\{w\ge b+T\}\cap B_s(x,r)}|w-b|d\nu\le \int_{B_s(x,r)}|w-b|d\nu\le C_r'.
    \end{equation*}
    Choose $T>4C'_r$. Since $\nu(B_s(x,r))\ge1$ which follows from $r \ge 1$, we obtain
    \begin{equation}
        \nu(\{\log v>\log(4v(y))+\frac{C_r'}{c_*}+T\}\cap B_s(x,r))\le \nu(\{w\ge b+T\}\cap B_s(x,r))< \frac{1}{4}\nu(B_s(x,r)).
    \end{equation}
    So the result follows with $C_L=4e^{\frac{C_r'}{c_*}+T}.$
\end{proof}

Now our remaining task will be to establish Lemma \ref{lem:reduction}. This will be done in several steps. The first step will be to establish the analogue of Lemma \ref{lem:sublevel} for $\omega_s,\,0< s\le 1$. For this purpose, we will need to first establish the analogue of Lemma \ref{lem:reduction} for $\omega_s,\,0<  s\le 1$. The implication from Lemma \ref{lem:reduction} to Lemma \ref{lem:sublevel} is almost identical to the above argument. 
However, the analogue of Lemma \ref{lem:reduction} for $\omega_t$ will be much easier to establish, given the lower Ricci bound of $\omega_t$. We will be using a Riemannian version of ABP estimate due to Wang-Zhang (which requires a Ricci lower bound). More specifically, we are going to establish: (with $d\mu_s=s^n \omega_s^n$ and $d\nu_s=\frac{d\mu_s}{\mu_s(B_s(x,1))}$)
\begin{lemma}\label{lem:sublevel-s}
For any $L\ge 1$ and $C_0\ge 0$, there exist $R(L)>r(L)>L$ and $C_L>1$ such that for any positive smooth supersolution $v$ satisfying $\Delta_{\omega_s}v\le C_0v$ on $B_s(x,R(L))$, one has 
\begin{equation*}
    \mu_s\big(\{v\le C_Lv(y)\}\cap B_s(x,r(L))\big)>\frac{3}{4}\mu_s(B_s(x,r(L))),\text{ for any $y\in B_s(x,L)$}.
\end{equation*}
Here the dependence of the constants is the same as Lemma \ref{lem:sublevel}.
\end{lemma}
It is going to be deduced from 
\begin{lemma}\label{lem:reduction-s}
    For any $L\ge 1$ and $C_0\ge 0$, there exist $c_*>0$ and $r(L)>L$ such that for any positive smooth supersolution $v$ satisfying $\Delta_{\omega_s}v \le C_0v$ on $B_s(x,r(L))$, one has:
    \begin{equation*}
        \nu_s\big(\{v\le 4v(y)\}\cap B_s(x,r(L))\big)\ge c_*,\text{ for any $y\in B_s(x,L)$}.
    \end{equation*}
   Here $r(L)$ depends only on $L,A$ and the background $(X,\omega)$, while $c_*$ may also depend on $C_0$.
\end{lemma}
The derivation of Lemma \ref{lem:sublevel-s} from Lemma \ref{lem:reduction-s} will require a cut-off function similar to Lemma \ref{lem:cut-off}. This will be easy under $\omega_s$ since we just need to take $\eta(\cdot)=\chi(d_s(x,\cdot))$, where $\chi$ is a suitable smooth function with compact support on $\mathbb{R}$ so that $|\partial \eta|_{\omega_s}$ is bounded and supported on a bounded $d_s$-ball.

In order to prove Lemma \ref{lem:reduction-s}, we need the following version of ABP estimates on Riemannian manifolds, due to Wang-Zhang \cite[Theorem~1.2]{Wang-Zhang}:
\begin{theorem}[Riemannian ABP estimate]\label{thm:ABP}
    Let $(M^m,G)$ be a smooth complete Riemannian manifold. Let $\Omega\subset M$ be a bounded domain. Let $F\subset M$ be a compact set, $a>0$ and $f\in C(\bar{\Omega})\cap C^2(\Omega)$. Define the contact set:
    \begin{equation*}
        \mathcal{C}=\{p\in \bar{\Omega}:\text{there exists }z\in F,\,f(p)+\frac{a}{2}d(p,z)^2=\min_{q\in \bar{\Omega}}(f(q)+\frac{a}{2}d^2(q,z))\}.
    \end{equation*}
    Suppose $\Ric(G)\ge -\kappa G$ with $\kappa\ge 0$ and $\mathcal{C}\subset \Omega$. Denote $\mathcal{S}(t)=\frac{\sinh(t)}{t},\,\mathcal{H}(t)=t\frac{\cosh(t)}{\sinh(t)}$, $\sigma(p)=\sqrt{\frac{\kappa}{m}}\frac{|\nabla f(p)|}{a}$. Then we have
   \begin{equation}\label{eqn:vol}
       vol_G(F)\le \int_{\mathcal{C}}\big[\mathcal{S}(\sigma(p))\big(\mathcal{H}(\sigma(p))+\frac{\Delta_Gf(p)}{ma}\big)\big]^mdvol_G(p).
   \end{equation}
\end{theorem}

Now we prove Lemma \ref{lem:reduction-s}.
\begin{proof}
    (of Lemma \ref{lem:reduction-s})Let $y\in B_s(x,L)$. Enlarge $C_2'$ to at least one and choose $D_0=10C_2'$ in Lemma \ref{lem:supersolution} and denote $\delta_*$ be the constants $\delta>0$ determined by Lemma  \ref{lem:supersolution} with this choice and we denote $B$ to be the function given by that lemma (centered at $y$), so that we have:
    \begin{equation*}
        |B-\min\{\delta_*d_s(y,\cdot),10C_2'\}|\le C_2',\,\,\Delta_{\omega_s}B\le C_1'.
    \end{equation*}
    Moreover, we make the following choices:
    \begin{equation*}
        r(L)=L+\frac{8C_2'}{\delta_*}.
    \end{equation*}
    So we are assuming that $v$ is defined on $B_s(x,r(L))$. We define
    \begin{equation*}
        W=1-\frac{v}{4v(y)}-\frac{B+C_2'}{8C_2'},\,\,U=W_+.
    \end{equation*}
    We observe that:
    \begin{enumerate}
        \item $W<1$ since $B+C_2'\ge 0$ and $v>0$.
        \item $W(y)\ge \frac{1}{2}$ since $|B(y)|\le C_2'$.
        \item $\{W>0\}\subset B_s(y,\frac{8C_2'}{\delta_*})\subset B_s(x,r(L)).$ And $v<4v(y)$ on $\{W>0\}$. Indeed, if $\delta_*d_s(y,\cdot)\ge 8C_2'$, then  $B\ge 8C_2'-C_2'=7C_2'$, so that $\frac{B+C_2'}{8C_2'}\ge 1$. Since $v>0$, this gives $W<0$.
        \item On $\{W>0\}$, one has 
        \begin{equation*}\Delta_{\omega_s}W\ge -\frac{C_0v}{4v(y)}-\frac{\Delta_{\omega_s}B}{8C_2'}\ge -C_0-\frac{C_1'}{4C_2'}:=-K_1.
        \end{equation*}
        Here we used that $0<v<4v(y)$ on $\{W>0\}$.
    \end{enumerate}
    From the above observations, it will be sufficient to show that $\nu_s(\{U>0\})\ge c_*$.

    Now we wish to use Theorem \ref{thm:ABP}. We take the real metric $G_s$ to be associated with $\omega_s$ with real dimension $m=2n$, real Laplacian $\Delta_{G_s}=2\Delta_{\omega_s}$ and volume form given by $\frac{\omega_s^n}{n!}$. From Lemma \ref{lem:comparison}, part (3), one has $\Ric(G_s)\ge -\kappa G_s$ for a uniform $\kappa>0$. We take
    \begin{equation*}
    \Omega=B_s(y,2),\,\,F=\overline{B_s(y,1/2}),\,\,a=1,\,\,f=-W.
    \end{equation*}
    Note that the closure of $\Omega$ is contained in $B_s(x,r)$ and so $f$ is defined and smooth there, and is continuous up to the boundary of $\Omega.$ For every $z\in F$ the value of $f(q)+\frac{d_s^2(q,z)}{2}$ at $y$ is at most $-\frac{1}{2}+\frac{1}{2}(\frac{1}{2})^2\le -\frac{3}{8}.$ On the other hand, for $q\in \partial \Omega$, we have $d_s(q,z)\ge \frac{3}{2}$, hence $f(q)+\frac{d^2(q,z)}{2}\ge -1+\frac{1}{2}(\frac{3}{2})^2\ge \frac{1}{8}$. That is, for $z\in F$, $\min_{q\in \bar{\Omega}}(f(q)+\frac{d^2_s(q,z)}{2})$ is actually achieved for $q\in \Omega$. This verifies $\mathcal{C}\subset \Omega$. Moreover, we also have $\mathcal{C}\subset \{W>0\}$ since if $f(q)\ge 0$ then $f(q)+\frac{d_s^2(q,z)}{2}\ge 0$ and cannot attain the minimum. On the contact set, $\Delta_{G_s}f=-2\Delta_{\omega_s}W\le 2K_1$ and $|\nabla f(q)|_{G_s}\le d_s(q,z)\le 5/2$. Thus the integrand in \eqref{eqn:vol} is uniformly bounded, and we obtain
    \begin{equation*}
        \mu_s(B_s(y,1/2))\le \mu_s(F)\le C\mu_s(\mathcal{C})\le C'\mu_s(\{U>0\})
    \end{equation*}
    Using Bishop-Gromov comparison theorem, we see that:
    \begin{equation*}
        \mu_s(B_s(y,\frac{1}{2}))\ge c_L\mu_s(B_s(y,L+1))\ge c_L\mu_s(B_s(x,1)).
    \end{equation*}
    So the result follows.
\end{proof}

With the help of Lemma \ref{lem:sublevel-s}, we need to compare volumes of unit balls at adjacent scales under the metric $g$. More precisely:
\begin{lemma}\label{lem:volume-compare}
    \begin{enumerate}
        \item There exists $R_0\ge 1$ such that for any $0< s,\,t\le 1$ with $\frac{1}{2}\le \frac{t}{s}\le 2$ one has:
        \begin{equation*}
            B_t(y,1)\subset B_s(y,R_0).
        \end{equation*}
        Here $R_0$ depends only on the bound $A$ in Theorem \ref{thm:elliptic} and the background $(X,\omega)$. 
        \item There exists $N>0$ such that for any $r>0$ and any $y\in B_s(x,r)$, one has:
        \begin{equation*}
            V_t(y)\ge c_r(\frac{t}{s})^NV_s(x),\,0<t\le s.
        \end{equation*}
        Here $N$ depends only on the bound $A$ in Theorem \ref{thm:elliptic} and the background $(X,\omega)$ and $c_r$ depends additionally on $r$.
    \end{enumerate}
\end{lemma}
Then we need the following version of Poincar\'e's inequality for the metric $g/s$. More precisely:
\begin{lemma}\label{lem:global-P}
    Let $0<t\le s\le 1$, we put $d\nu=\frac{d\mu}{V_s(x)}$ where $d\mu=g^n$, and for a function $w$ on $X$, we define:
    \begin{equation*}
        \mathcal{A}_tw(z)=\frac{1}{V_t(z)}\int_{B_t(z,1)}w(q)d\mu(q).
    \end{equation*}
    Then for each globally Lipschitz function $w$ on $X$, one has
    \begin{equation}
        \|w-\mathcal{A}_tw\|_{L^2(\nu)}\le C\sqrt{\frac{t}{s}}\bigg(\int_X|\partial w|^2_{g/s}d\nu\bigg)^{\frac{1}{2}}.
    \end{equation}
    \end{lemma}

Now we explain how to use Lemma \ref{lem:volume-compare} and \ref{lem:global-P} to complete the proof of Lemma \ref{lem:reduction}.
\begin{proof}
    (of Lemma \ref{lem:reduction}, using Lemma \ref{lem:volume-compare} and Lemma \ref{lem:global-P})
Let $U,\,W$ be defined in a similar way as in the proof of Lemma \ref{lem:reduction-s}, but the function $B$ is constructed with respect to the metric $g/s$. Namely we choose $D_0=10C_2'$ in Proposition \ref{prop:supersolution} and we denote $\delta_*>0$ to be the constant determined by that Proposition. So that the function $B$ satisfies:
\begin{equation*}
    |B-\min\{\delta_*d_s(y,\cdot),10C_2'\}|\le C_2',\,\,\Delta_{g/s}B\le C_1'.
\end{equation*}
We also make the choice $r(L)=L+\frac{8C_2'}{\delta_*}$ and we assume that $v$ is defined on $B_s(x,r(L))$. We also define as before:
\begin{equation*}
    W=1-\frac{v}{4v(y)}-\frac{B+C_2'}{8C_2'},\,\,U=W_+.
\end{equation*}
The properties of $U$ and $W$ listed in the proof of Lemma \ref{lem:reduction-s} still hold, but with $\omega_s$ replaced with $g/s$. In particular, we have $\Delta_{g/s}W\ge -K_1$ on $\{W>0\}.$

    For $k\ge 0$ we define
    \begin{equation*}
        w_k=(U-k)_+,\,\,E_k=\{U>k\},\,\,m_k=\nu(E_k),\,\,I_k=\int_Xw_kd\nu.
    \end{equation*}
    Note that $w_k$ is supported on $E_k$ which is contained in $\{W>0\}$, we have:
    \begin{equation}
        \int_X|\partial w_k|^2_{g/s}d\nu=-\int_{E_k}w_k\Delta_{g/s}Wd\nu\le K_1\int_{E_k}w_kd\nu=K_1I_k.
    \end{equation}
    For $z\in E_k\subset \{W>0\}\subset B_s(x,r)$, we can conclude from Lemma \ref{lem:volume-compare}, part (2) that for $0<t\le s$:
    \begin{equation}\label{eqn:7.21N}
        \mathcal{A}_tw_k(z)=\frac{1}{V_t(z)}\int_{B_t(z,1)}w_kd\mu \le \frac{V_s(x)}{V_t(z)}I_k\le C_*(\frac{s}{t})^NI_k.
    \end{equation}
    Here the constant $C_*$ depends on $r$ hence eventually on $L$. For those $k$ with $0<m_k\le (2C_*)^{-1}$ we can choose $t$ so that $\frac{t}{s}=(2C_*m_k)^{\frac{1}{N}}$. This would give:
    \begin{equation}
        \int_{E_k}\mathcal{A}_tw_kd\nu\le \nu(E_k)\cdot C_*\cdot (2C_*m_k)^{-1}I_k\le \frac{1}{2}I_k.
    \end{equation}
    Therefore
    \begin{equation}\label{eqn:7.23N}
        \frac{I_k}{2}\le \int_{E_k}(w_k-\mathcal{A}_tw_k)d\nu\le m_k^{\frac{1}{2}}\|w_k-\mathcal{A}_tw_k\|_{L^2(\nu)}\le Cm_k^{\frac{1}{2}}\sqrt{\frac{t}{s}}I_k^{\frac{1}{2}}.
    \end{equation}
    In the last inequality, we used Lemma \ref{lem:global-P}. Using (\ref{eqn:7.23N}) and $\frac{t}{s}=(2C_*m_k)^{\frac{1}{N}}$, we can conclude that:
    \begin{equation}\label{eqn:7.24N}
        I_k\le C_3m_k^{1+\frac{1}{N}}.
    \end{equation}
    Note that (\ref{eqn:7.24N}) would also hold for $m_k\ge (2C_*)^{-1}$ by enlarging the constant $C_3$ since $w_k\le 1$ hence $I_k\le m_k$. On the other hand, for $l>k$ one has
    \begin{equation*}
  I_k=\int_{E_k}w_kd\nu\ge (l-k)m_l,\text{ since $w_k\ge l-k$ on $E_l$}
       \end{equation*}
       Therefore
       \begin{equation}\label{eqn:7.25N}
           (l-k)m_l\le C_3m_k^{1+\frac{1}{N}},\,\,l>k\ge 0.
       \end{equation}
       We define $k_0=0$, and we define $k_j$ inductively so that $k_{j+1}=k_j+2C_3m_{k_j}^{\beta}$, $\beta=\frac{1}{N}$. (\ref{eqn:7.25N}) would give $m_{k_{j+1}}\le \frac{1}{2}m_{k_j}$. Therefore, $m_{k_j}\le 2^{-j}m_{k_0}=2^{-j}m_0.$
Moreover, $k_{\infty}\le \sum_{j\ge 0}2C_3(2^{-j})^{\beta}m_0^{\beta}=C_4m_0^{\beta}$. We have $\nu\{U>k_{\infty}\}=0$, which implies $U\le k_{\infty}$ on $X$. On the other hand, $U(y)\ge \frac{1}{2}$, which gives:
\begin{equation*}
    \frac{1}{2}\le k_{\infty}\le C_4m_0^{\beta}.
\end{equation*}
       This gives $\nu(\{U>0\})\ge c_*$.
       \end{proof}

Now it only remains to establish Lemma \ref{lem:volume-compare} and Lemma \ref{lem:global-P}. First we prove Lemma \ref{lem:volume-compare}.
\begin{proof}
    (Of Lemma \ref{lem:volume-compare}) First we prove part (1) and we assume $\frac{1}{2}\le \frac{t}{s}\le 2$. Let $y,\,z\in X$ with $d_t(y,z)\le 1.$ For both $p=y,\,z$, we use Lemma \ref{lem:supersolution} with distance $d_s$ and operator $\omega_t$, with $D_0$ to be chosen below. Let $\delta>0$ to be the corresponding constant given by Lemma \ref{lem:supersolution} with this choice of $D_0$. Let $B_p$ be the function given by Lemma \ref{lem:supersolution}, so that:
    \begin{equation}
        \Delta_{\omega_t}B_p\le C_1',\,\,|B_p-\min\{\delta d_s(p,\cdot),D_0\}|\le C_2'.
    \end{equation}
    Define $v_p=B_p+C_2'+1$. Note that $C_1',\,C_2'$ are independent of $D_0$. We can see that:
    \begin{equation*}
        v_p\ge 1,\,\,\Delta_{\omega_t}v_p\le C_1'\le C_1'v_p,\,\,v_p(p)\le 2C_2'+1.
    \end{equation*}
    We wish to apply Lemma \ref{lem:sublevel-s} with $L=2$ and with $s$ replaced by $t$. We first choose $p=y$ and $x=y$ in Lemma \ref{lem:sublevel-s} so as to conclude that:
    \begin{equation}\label{eqn:7.27N}
        \mu_t\big(\{v_y\le C_Lv_y(y)\}\cap B_t(y,r)\big)>\frac{3}{4}\mu_t(B_t(y,r)).
    \end{equation}
    Then we choose $p=z$ and $x=y$ in Lemma \ref{lem:sublevel-s} so as to conclude that:
    \begin{equation}\label{eqn:7.28N}
        \mu_t\big(\{v_z\le C_Lv_z(z)\}\cap B_t(y,r)\big)>\frac{3}{4}\mu_t(B_t(y,r)).
    \end{equation}
    Combining (\ref{eqn:7.27N}) and (\ref{eqn:7.28N}), there exists $q\in B_t(y,r)$, such that 
    \begin{equation*}
        v_y(q)\le C_Lv_y(y)\le C_L(2C_2'+1),\,\,v_z(q)\le C_L(2C_2'+1).
    \end{equation*}
    Therefore, we get that, with $p=y,\,z$
    \begin{equation*}
        \min\{\delta d_s(p,q),D_0\}\le B_p(q)+C_2'=v_p(q)-1\le C_L(2C_2'+1)-1.
    \end{equation*}
    Now we make a choice of $D_0$ so that $D_0=C_L(2C_2'+1)$, then we will get $d_s(p,q)\le \frac{D_0}{\delta}$ with $p=y,\,z$. So that $d_s(y,z)\le 2\frac{D_0}{\delta}$ and $R_0=2\frac{D_0}{\delta}$.

    Part (2) comes from iterating the part (2). First we consider the case when $x=y$. We have from part (1)
    \begin{equation*}
        V_t(y)\le \mu(B_s(y,R_0))\le C_{R_0}V_s(y). 
    \end{equation*}
    Switching $t$ and $s$, we see that there is $Q>1$ such that:
    \begin{equation*}
        Q^{-1}V_t(y)\le V_s(y)\le QV_t(y),\,\,\frac{1}{2}\le \frac{t}{s}\le 2.
    \end{equation*}
    For $0<t\le s$, put $k=\lceil\log_2(s/t)\rceil$. Iterating part (1) over at most $k$ adjacent scales yields
\[
V_t(y)\ge Q^{-k}V_s(y)\ge Q^{-1}(t/s)^{\log_2 Q}V_s(y).
\]
If $d_s(x,y)\le r$, then $B_s(x,1)\subset B_s(y,r+1)$, so $V_s(y)\ge c_r V_s(x)$ by Corollary~\ref{cor:6.2New}.\end{proof}

Finally we prove Lemma \ref{lem:global-P}. 

\begin{proof}
    (of Lemma \ref{lem:global-P}) For any $z\in X$, we know from Lemma \ref{lem:volume-compare}, part (1) that there is $R_0>0$ such that
    \begin{equation*}
        B_{\frac{t}{2}}(z,1)\subset B_t(z,R_0),\,\,B_t(z,1)\subset B_t(z,R_0),\,\,V_{\frac{t}{2}}(z)\asymp V_t(z).
    \end{equation*}
    Therefore, for any $b\in \mathbb{R}$, we see that
    \begin{equation*}
    \begin{split}
        &|\mathcal{A}_tw(z)-\mathcal{A}_{\frac{t}{2}} w(z)|\le |\mathcal{A}_tw(z)-b|+|\mathcal{A}_{\frac{t}{2}}w(z)-b|\le \frac{1}{V_t(z)}\int_{B_t(z,1)}|w(q)-b|d\mu(q)\\
        &+\frac{1}{V_{\frac{t}{2}}(z)}\int_{B_{\frac{t}{2}}(z,1)}|w(q)-b|d\mu(q)\le \frac{C}{V_t(z)}\int_{B_t(z,R_0)}|w(q)-b|d\mu(q)=C\int_{B_t(z,R_0)}|w(q)-b|d\nu(q).
        \end{split}
    \end{equation*}
    Then we use Lemma \ref{lem:Poincare-g} to conclude that 
    \begin{equation}\label{eqn:7.29N}
    \begin{split}
  &|\mathcal{A}_tw(z)-\mathcal{A}_{\frac{t}{2}}w(z)|^2\le \frac{C}{\mu(B_t(z,1)}\int_{B_t(z,5R_0)}|\partial w|^2_{g/t}d\mu\\
  &=\frac{C}{\mu(B_t(z,1))}\frac{t}{s}\int_{B_t(z,5R_0)}|\partial w|^2_{g/s}d\mu
  \end{split}
       \end{equation}
       Now we integrate (\ref{eqn:7.29N}), we see that:
       \begin{equation*}
       \begin{split}
           &\int_X|\mathcal{A}_tw(z)-\mathcal{A}_{\frac{t}{2}}w(z)|^2d\nu(z)\le \frac{Ct}{s}\int_X\frac{1}{\mu(B_t(z,1))}\int_{B_t(z,5R_0)}|\partial w|^2_{g/s}(q)d\mu(q)d\nu(z)\\
           &=\frac{Ct}{sV_s(x)}\int_X|\partial w|^2_{g/s}(q)d\mu(q)\int_{B_t(q,5R_0)}\frac{1}{\mu(B_t(z,1))}d\mu(z).
           \end{split}
       \end{equation*}
       For $z\in B_t(q,5R_0)$, we have by Bishop-Gromov comparison that 
       \begin{equation*}\mu(B_t(z,1))\ge c_{R_0}\mu(B_t(z,10R_0))\ge c_{R_0}\mu(B_t(q,5R_0)).
       \end{equation*}
       So that we get:
       \begin{equation*}
           \|\mathcal{A}_tw-\mathcal{A}_{\frac{t}{2}}w\|_{L^2(\nu)}\le C'\sqrt{\frac{t}{s}}\big(\int_X|\partial w|^2_{g/s}d\nu\big)^{\frac{1}{2}}.
       \end{equation*}
       Replacing $t$ by $t_j=2^{-j}t$ and summing over $j$ gives, for each integer $J>0$, we have:
       \begin{equation*}
           \|\mathcal{A}_{t_J}w-\mathcal{A}_tw\|_{L^2(d\nu)}\le C'\sqrt{\frac{t}{s}}\sum_{j=0}^{J-1}2^{-\frac{j}{2}}\big(\int_X|\partial w|^2_{g/s}d\nu\big)^{\frac{1}{2}}.
       \end{equation*}
       Let $J\rightarrow \infty$ and use that $\mathcal{A}_{t_J}w\rightarrow w$ pointwise which we justify below, so that the result follows.
\end{proof}
\begin{lemma}\label{lem:justify-convergence}
    There exists $C_g>0$, such that for any $z\in X$ one has $B_t(z,1)\subset B_g(z,\sqrt{C_gt})$. In particular, one has $\mathcal{A}_tw(z)\rightarrow w$ for every $z\in X$ and $t\rightarrow 0$. Here $B_g$ denotes the geodesic ball under the metric $g$, and $C_g$ depends on the holomorphic bisection curvature of $g$. 
\end{lemma}
Even though Lemma \ref{lem:justify-convergence} involves a bound that depends on the particular choice of $g$ and not uniformly bounded for the class of metrics specified in (\ref{thm:elliptic}), such a bound never enters into the estimate of Theorem \ref{thm:elliptic}, and it is only used to justify the convergence of $\mathcal{A}_tw(z)$. Note that the claimed convergence result follows immediately from Proposition \ref{prop:geometry}, but whose proof relies on Lemma \ref{lem:Poincare-g}, and it is circular reasoning. 
\begin{proof}[Proof of Lemma \ref{lem:justify-convergence}]
    From Lemma \ref{lem:comparison}, we see that $\Ric(\omega_t)\ge -C\omega_t$ for some uniform $C>0$. We then apply the Chern-Lu inequality to the identity map: $(X,\omega_t)\rightarrow (X,g)$, and conclude that:
    \begin{equation*}
        \Delta_{\omega_t}\log \tr_{\omega_t}g\ge -C_1-K_g\tr_{\omega_t}g.
    \end{equation*}
    Here $K_g$ depends on bound for the holomorphic bisection curvature of $g$.
    On the other hand,
    \begin{equation*}
        \Delta_{\omega_t}\psi_t=n-\frac{1}{t}\tr_{\omega_t}g.
    \end{equation*}
   Let $B=K_g+1$, we can conclude that:
   \begin{equation*}
       \Delta_{\omega_t}\big(\log \tr_{\omega_t}g-B\psi_t\big)\ge (\frac{B}{t}-K_g)\tr_{\omega_t}g-C_{1,g}\ge \frac{1}{t}\tr_{\omega_t}g-C_{1,g}.
   \end{equation*}
   Assume that $\log\tr_{\omega_t}g-B\psi_t$ achieves maximum at $p$, then at $p$, we have $\tr_{\omega_t}g\le tC_{1,g}$ hence we can conclude that:
   \begin{equation*}
     \log\tr_{\omega_t}g-B\psi_t\le \log(C_{1,g}t)+BA,
   \end{equation*}
   where we used the bound that $|\psi_t|\le A$. This proves $tr_{\omega_t}g\le Ct$, where $C$ could depend on the curvature bound of $g$.
\end{proof}

\section{Extensions of Theorem \ref{thm:elliptic}}
The proof of Theorem \ref{thm:elliptic} uses the fact that after locally subtracting a smooth potential, the function $Q$ can be made harmonic with respect to $g$. The goal of this section is to obtain Poisson estimates for $\Delta_g$, namely when the right hand side is nonzero.  More specifically, we wish to prove that:
\begin{proposition}\label{prop:extension}
    Let $g\in [\omega]$ be a smooth K\"ahler metric with $e^{-A}\omega^n\le g^n\le e^A\omega^n$. For $n<p<\infty$ there exist $\alpha\in (0,1)$ and $C>0$, depending only on the background $(X,\omega)$, $A$, $p$, so that the following holds:
    \begin{enumerate}
        \item If $u$ and $f$ are smooth real-valued functions such that $|\Delta_gu|\le B\tr_g\omega+|f|$ for some $B\ge 0$, then 
        \begin{equation}\label{eqn:estimate-extended}
            \|u-\bar{u}_{\omega}\|_{C^{\alpha}(X,\omega)}\le C(B+\|f\|_{L^p(X,\omega^n)}).
        \end{equation}
        Here $\bar{u}_{\omega}=\frac{\int_Xu\omega^n}{\int_X\omega^n}$.
        \item  For $i=0,1$, let $F_i$ be smooth and positive with $\int_XF_i\omega^n=V$, and let $u_i$ be smooth potentials satisfying
        \begin{equation*}(\omega+dd^cu_i)^n=F_i\omega^n,\,\omega+dd^cu_i>0,\,\,\bar{u}_{i,\omega}=0,\,\,e^{-A}\le F_i\le e^A.
        \end{equation*}
        Then 
        \begin{equation*}
            \|u_1-u_0\|_{C^{\alpha}(X,\omega)}\le C\|F_1-F_0\|_{L^p(X,\omega)}.
        \end{equation*}
    \end{enumerate}
\end{proposition}
We are going to derive this proposition as a corollary of the geometry of the family of metrics. For this we are going to need an improved version of the diameter estimate given by Proposition \ref{prop:geometry} part (1). More specifically, we have:
\begin{lemma}\label{lem:better-diam}
    There exists $\gamma>0$ such that for every $R>0$ there exists a constant $C_R$ satisfying:
    \begin{equation*}
        \diam_{\omega} B_s(x,R)\le C_Rs^{\gamma},\,\,\,x\in X,\,\,0<s\le 1.
    \end{equation*}
    The exponent $\gamma$ depends only on $(X,\omega)$ and $A$.
\end{lemma}
\begin{proof}
    Let $L_0$ be as in Proposition~\ref{prop:geometry}, part (2). Fix $L>\max\{4L_0+1,R(L_0)\}$, where $R(L_0)$ is given by Proposition~\ref{prop:osc}, and take $M=M(L)$ as in Proposition~\ref{prop:geometry} part (2).

Choose finitely many pairs of concentric holomorphic coordinate balls $U_i'\Subset U_i$ such that the $U_i'$ cover $X$ and each chart extends past $\overline{U_i}$. By Proposition~\ref{prop:geometry}, part (1) there is a uniform $s_*\in(0,1]$ such that, for $x\in U_i'$,
\[
 B_t(x,L)\subset U_i\qquad (0<t\le s_*).
\]
Thus we can use the same coordinates at every scale in the iteration.

Fix $x\in U_i'$ and let $q$ be a bounded real $g$-harmonic function on $U_i$. By Proposition \ref{prop:oscillation} and proposition \ref{prop:geometry}, part (2), for $Mt\le s_*$ we have
\[
 \begin{aligned}
 \osc_{B_t(x,L_0)}q
 &\le (1-\delta(L_0))\osc_{B_t(x,R(L_0))}q\\
 &\le (1-\delta(L_0))\osc_{B_{Mt}(x,L_0)}q.
 \end{aligned}
\]
For $0<s\le s_*$, let $J$ be the largest integer with $M^Js\le s_*$. Iterating and using $M^Js>s_*/M$, we obtain
\begin{equation}\label{eq:power}
 \osc_{B_s(x,L_0)}q
 \le (1-\delta(L_0))^J\osc_{U_i}q
 \le Cs^\gamma\osc_{U_i}q,\qquad
 \gamma=\frac{-\log(1-\delta(L_0))}{\log M}>0.
\end{equation}

In holomorphic coordinates $z=(z^1,\ldots,z^n)$ on $U_i$, we have $\Delta_g z^k=g^{a\bar b}\partial_a\partial_{\bar b}z^k=0$. Following the argument in the proof of Theorem \ref{thm:elliptic} (from Proposition \ref{prop:geometry} and \ref{prop:oscillation}), and more specifically the argument that leads to (\ref{eqn:5.8New}), we can conclude that the real and imaginary parts of each $z^k$ satisfy the following estimate:
\[
 \osc_{B_s(x,L_0)}\Re z^k+\osc_{B_s(x,L_0)}\Im z^k\le Cs^\gamma.
\]
The constant is uniform since the coordinate functions are bounded on the finitely many balls $U_i$. For $a,b\in B_s(x,L_0)$, the straight segment joining their coordinate images lies in the coordinate ball. Since $\omega\le C\omega_{\mathrm{Euc}}$ there, we obtain
\[
 d_\omega(a,b)\le C|z(a)-z(b)|_{\mathrm{Euc}}\le Cs^\gamma.
\]
This proves the estimate for $R=L_0$ and $s\le s_*$.

For any fixed $R>0$, put $M_R=M(\max\{R,1\})$. By Proposition~\ref{prop:geometry}, part (2), if $M_Rs\le s_*$, then
\[
 \diam_\omega B_s(x,R)
 \le \diam_\omega B_{M_Rs}(x,L_0)
 \le C(M_Rs)^\gamma.
\]
For $s>s_*/M_R$ the conclusion follows by increasing $C_R$ since $\diam_{\omega}X$ is finite.
\end{proof}

Now we are ready to prove Proposition \ref{prop:extension}
\begin{proof}[Proof of Proposition~\ref{prop:extension}]
Normalize $\sup_X\varphi=0$ for $g=\omega+\ddc\varphi$. By
Lemma~\ref{lem:osc}, \eqref{eq:static} holds with a uniform constant.

By homogeneity assume $B+\|f\|_{L^p(X,\omega^n)}=1$, the zero case
being immediate. By Yau's theorem \cite{Yau} choose $\sup_X\psi=0$ with
\[
 \omega_\psi^n=Z^{-1}(1+f^2)^{n/2}g^n,\qquad
 Z=V^{-1}\int_X(1+f^2)^{n/2}g^n .
\]
Here $1\le Z\le C$. The density with respect to $\omega^n$ is uniformly
bounded in $L^{p/n}$, where $p/n>1$. The H\"older estimate for the
complex Monge-Amp\'ere equation \cite[Theorem~3.1]{DDGHKZ} therefore gives
$\|\psi\|_{C^\kappa(X,\omega)}+\|\varphi\|_{C^\kappa(X,\omega)}\le C$
for some $\kappa>0$. Set $a=Z^{1/n}/n$ and
$b=B\varphi+a(\varphi-\psi)$. The arithmetic--geometric mean inequality
gives $a\tr_g\omega_\psi\ge\sqrt{1+f^2}$. Hence
\[
 \Delta_g b=n(B+a)-B\tr_g\omega-a\tr_g\omega_\psi
 \le C_0-|\Delta_g u|,\qquad \|b\|_{C^\kappa(X,\omega)}\le C,
\]
where $C_0>0$ is uniform.

Since $b$ is uniformly H\"older continuous, Lemma~\ref{lem:better-diam} gives, for every fixed $R>0$,
\begin{equation}\label{eq:powerdiam}
 \osc_{B_s(x,R)}b\le C\bigl(\diam_\omega B_s(x,R)\bigr)^\kappa
 \le C_Rs^{\kappa\gamma}\qquad (0<s\le1).
\end{equation}

Fix $L\ge1$ and let $R(L)$ be given by Lemma~\ref{lem:sublevel} for $\chi=g/s$ and the inequality $\Delta_{g/s}v\le v$. On $B_s(x,R(L))$ put
\[
 v_\pm=\pm u-\inf_{B_s(x,R(L))}(\pm u)+b-\inf_{B_s(x,R(L))}b+C_0s.
\]
Both functions are positive and $\Delta_{g/s}v_\pm\le C_0s\le v_\pm$.
For $y,z\in B_s(x,L)$ the sublevel sets for $v_+$ at $y$ and $v_-$ at $z$ intersect. At a point of intersection, $v_++v_-$ is at least $\osc_{B_s(x,R(L))}u$. Thus
\[
 \begin{aligned}
 \osc_{B_s(x,R(L))}u
 &\le C_L\bigl(v_+(y)+v_-(z)\bigr)\\
 &\le C_L\bigl(\osc_{B_s(x,R(L))}u+u(y)-u(z)
       +2\osc_{B_s(x,R(L))}b+2C_0s\bigr).
 \end{aligned}
\]
Taking the infimum of $u(y)-u(z)$ over $y,z\in B_s(x,L)$ gives
\begin{equation}\label{eq:forced-decay}
 \osc_{B_s(x,L)}u
 \le (1-C_L^{-1})\osc_{B_s(x,R(L))}u+2\osc_{B_s(x,R(L))}b+2C_0s.
\end{equation}
At $s=1$ we have $\omega_1\le C\omega$ by Lemma~\ref{lem:comparison}
and \eqref{eqn:regularized}. Taking $L$ larger than the resulting
diameter bound makes both balls equal to $X$. Consequently
$\osc_Xu\le C$.

Now take $L=L_0$ and write $O(s)=\osc_{B_s(x,L_0)}u$ and $\tau=1-C_{L_0}^{-1}\in(0,1)$. By \eqref{eq:forced-decay},
\[
 O(s)\le \tau\osc_{B_s(x,R(L_0))}u+2\osc_{B_s(x,R(L_0))}b+2C_0s.
\]
By Proposition~\ref{prop:geometry} part (2), we can choose $M\ge2$ such that whenever $Ms\le1$,
\[
 B_s(x,R(L_0))\subset B_{Ms}(x,L_0).
\]
Hence $\osc_{B_s(x,R(L_0))}u\le O(Ms)$. Applying \eqref{eq:powerdiam} with $R=R(L_0)$ gives
\[
 \osc_{B_s(x,R(L_0))}b
 \le C\bigl(\diam_\omega B_s(x,R(L_0))\bigr)^\kappa
 \le Cs^{\kappa\gamma}.
\]
Substituting these bounds and using $s^{\kappa\gamma}+s\le2s^{\min\{1,\kappa\gamma\}}$ for $0<s\le1$, we obtain
\[
 O(s)\le\tau O(Ms)+Cs^{\kappa\gamma}+2C_0s
 \le\tau O(Ms)+Cs^{\min\{1,\kappa\gamma\}}.
\]
Choose $0<\sigma<\min\{1,\kappa\gamma\}$ so that $\tau M^\sigma<1$.
Dividing by $s^\sigma$ and iterating up to a scale in $(1/M,1]$
gives $O(s)\le Cs^\sigma$. The inclusion
$B_\omega(x,c's^{n/2})\subset B_s(x,L_0)$ used in the proof of
Theorem~\ref{thm:elliptic} proves \eqref{eqn:estimate-extended} for
$0<\alpha<\min\{1,2\sigma/n\}$.

For part (2), let $F_t=(1-t)F_0+tF_1$ and solve
$g_t^n=F_t\omega^n$ with $g_t=\omega+\ddc u_t$ and $\bar u_{t,\omega}=0$.
The solutions depend smoothly on $t$ by the implicit function theorem
on normalized potentials. Differentiating gives
\[
 \Delta_{g_t}\dot u_t=(F_1-F_0)/F_t,\qquad
 \overline{\dot u_t}_\omega=0 .
\]
Apply part (1) with $B=0$ and integrate from zero to one.

\end{proof}


\begin{thebibliography}{99}
\fontsize{9}{10}\selectfont
\raggedright

\bibitem{Aub}
T.~Aubin, \emph{\'Equations du type Monge-Amp\'ere sur les vari\'et\'es k\"ahl\'eriennes compactes},
C. R. Acad. Sci. Paris S\'er. A-B \textbf{283} (1976), A119--A121.

\bibitem{AFLR}
D.~Azagra, J.~Ferrera, F.~L\'opez-Mesas, and Y.~Rangel,
\emph{Smooth approximation of Lipschitz functions on Riemannian manifolds},
J. Math. Anal. Appl. \textbf{326} (2007), 1370--1378.

\bibitem{pcBDL}
R.~J.~Berman, T.~Darvas, and C.~H.~Lu, \emph{Convexity of the extended K-energy and the large time
behavior of the weak Calabi flow}, Geom. Topol. \textbf{21} (2017), 2945--2988.

\bibitem{pcReg}
R.~J.~Berman, T.~Darvas, and C.~H.~Lu, \emph{Regularity of weak minimizers of the K-energy and
applications to properness and K-stability},
Ann. Sci. \'Ec. Norm. Sup\'er. (4) \textbf{53} (2020), 267--289.

\bibitem{CG}
L.~A.~Caffarelli, and C.~E.~Guti\'errez,
\emph{Properties of the solutions of the linearized Monge-Amp\'ere equation},
Amer. J. Math. \textbf{119} (1997), 423--465.

\bibitem{Calabi}
E.~Calabi, \emph{Extremal K\"ahler metrics}, Seminar on Differential Geometry,
Ann. of Math. Stud. \textbf{102}, Princeton Univ. Press, Princeton, 1982, 259--290.

\bibitem{CalabiII}
E.~Calabi, \emph{Extremal K\"ahler metrics II}, Differential Geometry and
Complex Analysis, Springer, Berlin, 1985, 95--114.

\bibitem{CalZ}
S.~Calamai and K.~Zheng. \emph{The Dirichlet and the weighted metrics for the space of K\"ahler metrics}, Math. Ann. \textbf{363} (2015), 817--856.

\bibitem{CC}
J.~Cheeger, and T.~H.~Colding,
\emph{Lower bounds on Ricci curvature and the almost rigidity of warped products},
Ann. of Math. (2) \textbf{144} (1996), 189--237.


\bibitem{CChII}
X.~Chen, and J.~Cheng, \emph{On the constant scalar curvature K\"ahler
metrics (II)---Existence results}, J. Amer. Math. Soc. \textbf{34}
(2021), 937--1009.

\bibitem{CCh}
X.~Chen, and J.~Cheng, \emph{On the constant scalar curvature K\"ahler metrics (III)---general automorphism group},
preprint (2018).

\bibitem{CH}
X.~Chen, and W.~He, \emph{On the Calabi flow}, Amer. J. Math.
\textbf{130} (2008), 539--570.

\bibitem{CHsurf}
X.~Chen, and W.~He, \emph{The Calabi flow on K\"ahler surfaces
with bounded Sobolev constant (I)}, Math. Ann. \textbf{354}
(2012), 227--261.

\bibitem{CHComplex}
X.~Chen, and W.~He,\emph{The complex Monge–Ampère equation on compact
Kähler manifolds}, Math. Ann.\textbf{354}
(2012), 1583--1600.

\bibitem{CZ}
X.~Chen, and K.~Zheng, \emph{The pseudo-Calabi flow},
J. Reine Angew. Math. \textbf{674} (2013), 195--251.


\bibitem{Chern}
S.-S.~Chern, \emph{On holomorphic mappings of Hermitian manifolds of the same dimension},
Entire Functions and Related Parts of Analysis, Proc. Sympos. Pure Math.
\textbf{11}, Amer. Math. Soc., Providence, RI, 1968, 157--170.

\bibitem{CY}
S.~Y.~Cheng, and S.-T.~Yau, \emph{Differential equations on Riemannian manifolds and their geometric applications},
Comm. Pure Appl. Math. \textbf{28} (1975), 333--354.

\bibitem{CT}
J.~Cheng and J.~Tian, \emph{An improvement of regularity result for pseudo Calabi flow}, \pcArx{2603.19405} (2026).

\bibitem{pcD}
T.~Darvas, \emph{The Mabuchi geometry of finite energy classes},
Adv. Math. \textbf{285} (2015), 182--219.

\bibitem{DR}
T.~Darvas, and Y.~A.~Rubinstein, \emph{Tian's properness conjectures and Finsler geometry of the
space of K\"ahler metrics},
J. Amer. Math. Soc. \textbf{30} (2017), 347--387.

\bibitem{DDGHKZ}
J.-P.~Demailly, S.~Dinew, V.~Guedj, P.~H.~Hiep, S.~Ko{\l}odziej, and A.~Zeriahi,
\emph{H\"older continuous solutions to Monge-Amp\'ere equations},
J. Eur. Math. Soc. \textbf{16} (2014), 619--647.

\bibitem{GT}
V.~Guedj, and T.~D.~T\^o, \emph{K\"ahler families of Green's functions},
J. \'Ec. polytech. Math. \textbf{12} (2025), 319--339.

\bibitem{HKP}
A.~Hassannezhad, G.~Kokarev, and I.~Polterovich,
\emph{Eigenvalue inequalities on Riemannian manifolds with a lower Ricci curvature bound},
J. Spectr. Theory \textbf{6} (2016), 807--835.

\bibitem{JMR}
T.~Jeffres, R.~Mazzeo, and Y.~A.~Rubinstein, \emph{K\"ahler--Einstein metrics with edge singularities},
Ann. of Math. (2) \textbf{183} (2016), 95--176.

\bibitem{KK}
K.~Kitamura, \href{https://github.com/KitaKen1/calabi-small-energy-singularity}{\emph{Small-energy finite-time singularities of Calabi flow}},
preprint and accompanying proof repository, October 2026.

\bibitem{Kol}
S.~Ko{\l}odziej, \emph{The complex Monge-Amp\'ere equation}, Acta Math. \textbf{180} (1998), 69--117.


\bibitem{Lu}
Y.-C.~Lu, \emph{Holomorphic mappings of complex manifolds},
J. Differential Geom. \textbf{2} (1968), 299--312.

\bibitem{OAI}
OpenAI, \href{https://github.com/openai/math/blob/main/preprints/A-finite-time-singularity-of-Calabi-flow-on-projective-space-September-24-2026/paper.pdf}{\emph{A finite-time singularity of Calabi flow on projective space}},
preprint, September 24, 2026.


\bibitem{TZ}
J.~Tian and K.~Zheng, \emph{Pseudo-Calabi Flow on Toric Variety}, \pcArx{2610.34340} (2026).


\bibitem{WZ}
J.~Wang, and B.~Zhou, \emph{Sobolev inequalities and regularity of the
linearized complex Monge-Amp\'ere and Hessian equations},
Trans. Amer. Math. Soc. \textbf{378} (2025), 447--475.

\bibitem{Wang-Zhang}
Y.~Wang and X.~Zhang, \emph{An Alexandroff--Bakelman--Pucci estimate on Riemannian manifolds}, Adv. Math. \textbf{232} (2013), 499--512.

\bibitem{Xu}
Y.~Xu, \emph{Interior H\"older estimate for the linearized complex
Monge-Amp\'ere equation}, Calc. Var. Partial Differential Equations
\textbf{63} (2024), Paper No.~202.

\bibitem{Yau}
S.-T.~Yau, \emph{On the Ricci curvature of a compact K\"ahler manifold and the complex Monge-Amp\'ere equation, I},
Comm. Pure Appl. Math. \textbf{31} (1978), 339--411.
\end{thebibliography}
\end{document}